\documentclass[11pt]{article}
\usepackage{microtype}
\usepackage{graphicx}
\usepackage{subcaption}
\usepackage{booktabs} 
\usepackage[colorlinks=true,allcolors=blue]{hyperref}       
\usepackage[numbers]{natbib}

\usepackage{amsmath}
\usepackage{amssymb}
\usepackage{mathtools}
\usepackage{amsthm}
\usepackage{xcolor,tikz}
\usepackage{tabularx}
\usepackage{threeparttable}
\usepackage{float}
\usepackage{makecell}
\usepackage{authblk}
\usepackage{longtable}
\usepackage[most]{tcolorbox}

\newtcolorbox{promptbox}[1]{
    colback=gray!5,
    colframe=gray!60,
    colbacktitle=gray!15,
    coltitle=black,
    fonttitle=\bfseries,
    title=#1,
    boxrule=0.5pt,
    arc=2pt,
    breakable,
    fontupper=\small
}
\usepackage[margin=1in]{geometry}

\title{Data-driven equation discovery with parameterized sparse regression and large language models}

\author[1]{William Anderson \thanks{Corresponding author's email address: \href{mailto:anderson316@llnl.gov}{{anderson316@llnl.gov}}}}
\author[1]{Tiras Lin}
\author[1]{Victoria Ehlinger}
\author[1]{Nirmit Deshpande}
\author[1]{Sarah Baker}
\author[1]{Eric Duoss}
\author[1]{Youngsoo Choi}

\affil[1]{Lawrence Livermore National Laboratory, Livermore, CA 94550, United States}

\date{}

\usetikzlibrary{arrows.meta,positioning}
\newcommand{\R}{\mathbb{R}}
\newcommand{\vc}[1]{\boldsymbol{#1}}
\newcommand{\id}{\mathrm{d}}
\newcommand{\proj}{G}
\newcommand{\eps}{\varepsilon}
\newcommand{\pmn}[1]{\ensuremath{{\scriptscriptstyle\,\pm #1}}}
\DeclareMathOperator*{\argmin}{arg\,min}

\newtheorem{theorem}{Theorem}
\newtheorem{corollary}{Corollary}

\usetikzlibrary{positioning,arrows.meta,calc}

\begin{document}

\maketitle

\begin{abstract}
Sparse identification of nonlinear dynamics (SINDy) offers a practical way to discover governing equations for dynamical systems from data. However, SINDy requires a suitable library of candidate functions to accurately identify the dynamics. Choosing this library is particularly difficult for nonpolynomial systems, where both the form of a term and its parameters may be unknown. We introduce weak SINDy with parameterized libraries (wSINDy-PL), which combines weak-form sparse regression with variable projection to select active terms and estimate their nonlinear shape parameters. Given oracle libraries containing the correct functional forms, wSINDy-PL recovers 42 of the 43 equations in the nonpolynomial systems of the ODEBench benchmark with noise-free data. Our local sensitivity analysis shows how errors in the estimated shape parameters can amplify errors in the linear coefficients, helping explain why symbolic recovery degrades under measurement noise. To construct libraries from data, we introduce LLM-wSINDy-PL, in which large language models (LLMs) propose and refine candidate functions. On clean ODEBench data, LLM-wSINDy-PL recovers 74.0\% of the 63 systems on average, compared to 28.3\% for the next-best LLM-guided baseline. Using a more capable LLM with a single agent, our approach recovers an average of 77.7\% of the 26 nonpolynomial systems.
\end{abstract}

\section{Introduction}
\label{sec:intro}

Discovering ordinary differential equations (ODEs) from data is central to many areas of science and mathematics.
Crucially, accurately fitting observed data does not necessarily imply recovery of the true underlying governing equations.
Rather than merely fitting the data, we often seek a sparse representation which reveals the underlying dynamics.
This is the primary motivation of Sparse Identification of Nonlinear Dynamics (SINDy) \cite{Brunton2016}, which assumes the true underlying dynamics may be represented by a small number of terms from a candidate library.
Sparse regression then selects the active terms in the library and fits coefficients to these terms.
Since its inception, many authors have developed different variations of the base algorithm  \cite{brunton2016control,fasel2022,kaheman2020,Messenger2021,Messenger2021a}.
Of particular relevance to this work is weak SINDy (wSINDy) \cite{Messenger2021,Messenger2021a}, which uses an integral form of the governing equations which helps discover dynamics from noisy trajectory data.

A key limitation of most SINDy-based methods is that the correct terms must be in a user-prescribed library.
While polynomial libraries are relatively straightforward to construct, nonpolynomial systems may contain functions with unknown nonlinear parameters, such as the frequency of a trigonometric function or the rate of an exponential function.
Several approaches have addressed this difficulty by introducing parameterized candidate libraries.
ADAM-SINDy \cite{viknesh2026} uses gradient-based optimization to simultaneously estimate the linear coefficients and nonlinear parameters, while \citet{champion2020} consider parameterized libraries within the sparse relaxed regularized regression (SR3) framework \cite{zheng2018}.
More recently, \citet{wendels2026} introduced parameterized SINDy for governing equations involving differential operators with unknown parameters.
Here, we instead focus on unknown parameters within the candidate library functions.
Although parameterized libraries provide greater flexibility in representing nonpolynomial systems, constructing suitable libraries still requires prior knowledge of the functional forms.

Several machine learning approaches provide an alternative approach to discovering governing equations without prescribing a candidate library.
For example, ODEFormer \cite{dAscoli2024} uses a transformer-based model to predict governing equations directly from trajectory data.
Several recent approaches also leverage large language models (LLMs) for symbolic regression and equation discovery.
LLM-SR \cite{Shojaee2025} and in-context symbolic regression \cite{Merler2024} combine LLM-generated symbolic expressions with numerical parameter fitting.
LLM-ODE \cite{bideh2026} uses LLMs to propose expressions within an evolutionary search, while LLM-ACES \cite{Abhyankar2026} uses LLMs to guide operator selection in PySR \cite{Cranmer2023}, combined with an active data-acquisition procedure.
Closer to our approach, \citet{Lin2026} uses LLMs to iteratively refine SINDy libraries, but does not consider candidate functions with unknown nonlinear shape parameters.

Despite these developments, recovering correct governing equations from data remains difficult, even when the learned models accurately approximate the observed dynamics \cite{la2021,ShojaeeBench2025}.
Furthermore, the strong-form regression employed by many of these approaches requires estimates of the time derivatives, which can be inaccurate in the presence of measurement noise.
These observations motivate combining the reasoning capabilities of LLMs with the sparsity promotion and numerical properties of weak-form regression.

To address the difficulty of representing nonpolynomial functions in SINDy, we introduce \textbf{weak SINDy with parameterized libraries (wSINDy-PL)}, which extends weak SINDy to library functions with unknown nonlinear shape parameters.
By exploiting the linear dependence of the governing equations on their coefficients, we use variable projection to estimate the nonlinear parameters and sequential thresholded least squares (STLS) to identify the active library functions.
While the weak formulation avoids numerical differentiation of trajectories, estimating nonlinear parameters introduces additional difficulties in the presence of measurement noise.
We examine these difficulties through a local sensitivity analysis of the parameterized regression problem.

To construct suitable libraries without prior knowledge of the governing equations, we introduce \textbf{LLM-wSINDy-PL}.
Rather than having an LLM propose complete governing equations, we use LLMs to propose and iteratively refine parameterized candidate libraries.
We leave the identification of the active functions and their parameters to our numerical solver.
Our approach leverages polynomial approximations obtained using wSINDy to guide library construction and avoid unnecessary LLM calls when no nonpolynomial functions are needed.

\paragraph{Contributions.}
We make three main contributions:
\begin{enumerate}
    \item We introduce wSINDy-PL, which combines parameterized weak-form regression, variable projection, and sparse regression to identify governing equations with unknown nonlinear shape parameters.
    We demonstrate improved symbolic recovery and reduced computational cost relative to existing parameterized SINDy methods on ODEBench.
    
    \item We examine recovery of nonpolynomial systems under measurement noise, and characterize the additional uncertainty in the linear coefficients arising from estimation of the nonlinear shape parameters.
    
    \item We introduce LLM-wSINDy-PL, which uses LLMs to construct and iteratively refine parameterized candidate libraries.
    On ODEBench, we demonstrate higher symbolic recovery rates at lower estimated LLM cost than the tested LLM-guided equation discovery baselines.
\end{enumerate}

\subsection{Outline}
The paper is organized as follows.
Section~\ref{sec:sindypl} introduces the problem setting and the wSINDy-PL algorithm.
Section~\ref{sec:numerical} evaluates the numerical performance of wSINDy-PL with user-prescribed libraries.
Section~\ref{sec:nonpoly_analysis} analyzes the sensitivity of the nonlinear parameters and its effect on recovery.
Section~\ref{sec:llmwSINDy-PL} describes the LLM-wSINDy-PL approach.
Section~\ref{sec:experiments} presents the results for LLM-wSINDy-PL, and Section~\ref{sec:discussion} contains our concluding remarks.

\section{Parameterized weak-form sparse regression}
\label{sec:sindypl}

\begin{figure}[t!]
    \centering
    \includegraphics[width=0.85\linewidth]{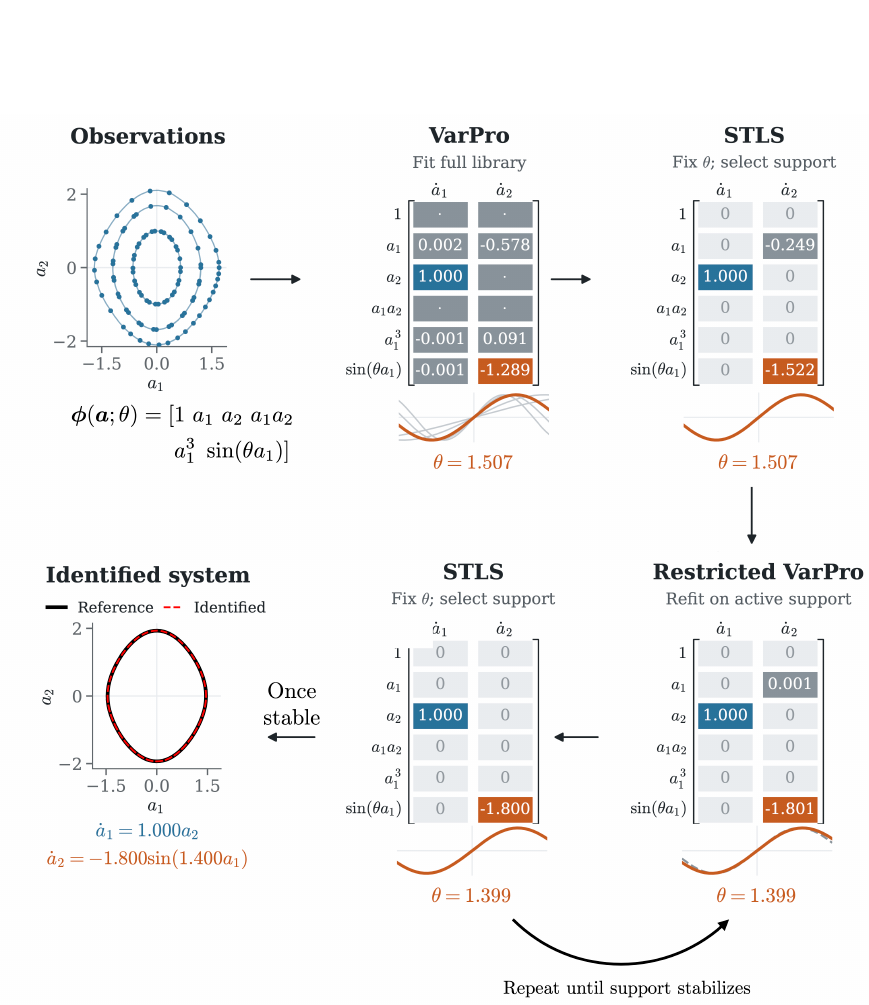}
    \caption{Illustration of wSINDy-PL for a pendulum with an unknown nonlinear shape parameter $\vc \theta$.
    Given observed trajectories and a parameterized candidate library, variable projection estimates the linear coefficients $\Xi$ and nonlinear shape parameter.
    We then alternate between sequential thresholded least squares (STLS) to sparsify the library functions and restricted variable projection to refine their coefficients and shape parameter.
    The coefficient matrices illustrate the evolution of $\Xi$, while the curves below illustrate the refinement of the parameterized nonlinear function.
    The resulting model provides a sparse representation of the governing equations.}
    \label{fig:wsindyPL_schema}
\end{figure}

We begin by describing the framework of wSINDy-PL.
Our formulation here closely follows wSINDy \cite{Messenger2021}, with the exception that we allow nonlinear shape parameters in our candidate libraries.
Figure \ref{fig:wsindyPL_schema} illustrates the wSINDy-PL algorithm.

\subsection{Problem setting}
\label{sec:setting}
We consider continuous dynamical systems of the form
\begin{equation}
    \dot{\vc a}(t)=\vc f(\vc a(t)), \qquad \vc a(0)=\vc a_0,
    \label{eq:govode}
\end{equation}
where $\vc a(t)\in\R^d$ is the state vector and $\vc f:\R^d\rightarrow\R^d$ is a vector field.
We observe $N_a$ trajectories at times $0=t_0<\cdots<t_{N_t}=T$ and refer to the $i$th trajectory at snapshot $t_j$ using the notation $\vc a_j^{(i)}=\vc a^{(i)}(t_j)$.
For simplicity, we assume the observation times are uniformly spaced, with $\Delta t=t_{j+1}-t_j$.
We assume no knowledge of the vector field $\vc f$ and seek to discover it directly from our provided snapshots $\vc a_j^{(i)}$.

Throughout this manuscript, $\|\cdot\|$ denotes the Euclidean norm for vectors and the Frobenius norm for matrices.
\label{sec:weak}

\subsection{Parameterized candidate libraries}

We assume the vector field $\vc f$ in \eqref{eq:govode} can be approximated by a linear combination of candidate functions,
\begin{equation}
    \vc f (\vc a) \approx \hat{\vc f }(\vc a) := \Xi^\top \vc\phi(\vc a;\vc\theta),
    \label{eq:model}
\end{equation}
where
\begin{equation}
    \vc\phi(\vc a;\vc\theta)
    =
    \bigl(
        \phi_1(\vc a;\vc\theta), \ldots, \phi_J(\vc a;\vc\theta)
    \bigr)^\top
    \in\R^J
\end{equation}
is a given library of $J$ candidate functions and $\Xi\in\R^{J\times d}$ contains the unknown coefficients.
We also extend SINDy to allow optional nonlinear shape parameters $\vc\theta \in \R^p$ in the library.
Candidate functions may include polynomial terms such as $a_1$, $a_1a_2$, and $a_1^2$, or nonpolynomial terms such as $a_1\sin(a_1)$ or $\exp(-\theta_1 a_1)$.
Including shape parameters gives much greater flexibility for nonpolynomial dynamical systems, as we only need the family of the nonlinearity, rather than the exact values of its parameters.
In standard SINDy variants, the library is specified by the user.
Later, we will show that LLM-wSINDy-PL instead leverages reasoning of LLM agents for library selection.

\subsection{Weak formulation}
Weak formulations have been used extensively for data-driven system identification and parameter estimation, particularly in the presence of measurement noise \cite{bortz2024,gurevich2019,Messenger2024a}.
Following \citet{Messenger2021}, to avoid estimating $\dot{\vc a}$ from the observations, we multiply \eqref{eq:govode} by a smooth, compactly supported test function $\psi_k(t)$ and integrate over time.
Integrating by parts then gives our weak-form dynamics
\begin{equation}
    -\int_0^T \dot{\psi}_k(t)\vc a(t)\,\id t
    =
    \int_0^T \psi_k(t) \vc f(\vc a(t))\,\id t.
    \label{eq:weak_rhs}
\end{equation}
The time derivative now acts on the known test function rather than the observed state.
Substituting the parameterized SINDy approximation \eqref{eq:model} yields
\begin{equation}
    -\int_0^T \dot{\psi}_k(t)\vc a(t)\,\id t
    \approx
    \Xi^\top \int_0^T \psi_k(t) \vc\phi(\vc a(t);\vc\theta)\,\id t.
\end{equation}
Several approaches have explored the selection of test functions and their supports \cite{Bortz2023,Messenger2021,tran2026}.
In this work, for simplicity we choose fixed test functions of the form
\begin{equation}
\psi_k(t)=
\begin{cases}
C_k(t-\alpha_k)^8 (\beta_k-t)^8,&\alpha_k\leq t\leq \beta_k,\\
0,&\text{otherwise},
\end{cases}
\label{eq:test_functions}
\end{equation}
where $[\alpha_k,\beta_k]$ is the support of $\psi_k$, and $C_k$ is chosen so that $\int_0^T \psi_k\ \id t=1$.
For all experiments here, test functions are uniformly distributed through the domain. 
Each test function has a support length of $30\Delta t$ and consecutive test functions have 80\% of their supports overlapping.

\subsubsection{Discrete weak formulation.}
We evaluate the weak form integral using our observed snapshots.
For the $i$th training trajectory, define the snapshot matrix
\begin{equation}
    A^{(i)}
    :=
    \bigl(
        \vc a_0^{(i)}, \ldots, \vc a_{N_t}^{(i)}
    \bigr)^\top
    \in\R^{(N_t+1)\times d}.
\end{equation}
We also define the library matrix $\Phi^{(i)}(\vc\theta)\in\R^{(N_t+1)\times J}$, whose entries are given by
\begin{equation}
    \Phi_{nj}^{(i)}(\vc\theta)
    :=
    \phi_j(\vc a_n^{(i)};\vc\theta).
\end{equation}

Let $\{\psi_k\}_{k=1}^{K_0}$ be a collection of compactly supported test functions.
Using numerical quadrature, we construct the matrices
\begin{equation}
    \Psi_{kn} = w_n\psi_k(t_n), 
    \qquad
    \dot\Psi_{kn} = w_n \dot{\psi}_k(t_n),
    \label{eq:quadrature_matrices}
\end{equation}
where $w_n$ are the trapezoidal quadrature weights and $\Psi,\dot\Psi\in\R^{K_0\times(N_t+1)}$.
The weak-form system for the $i$th trajectory is then
\begin{equation}
    B^{(i)} \approx \proj^{(i)}(\vc\theta)\Xi,
\end{equation}
where
\begin{equation}
    B^{(i)} = -\dot\Psi A^{(i)}, 
    \qquad
    \proj^{(i)}(\vc\theta) = \Psi \Phi^{(i)}(\vc\theta).
    \label{eq:weakeatures}
\end{equation}
Thus, constructing the weak-form system requires only matrix multiplication of the observed trajectories and evaluated candidate functions with the quadrature matrices.

Finally, we concatenate the weak-form systems from all $N_a$ training trajectories
\begin{equation}
    \begin{aligned}
    B &=
    \bigl(
        (B^{(1)})^\top,
        \ldots,
        (B^{(N_a)})^\top
    \bigr)^\top,\\
    \proj(\vc\theta) &=
    \bigl(
        (\proj^{(1)}(\vc\theta))^\top,
        \ldots,
        (\proj^{(N_a)}(\vc\theta))^\top
    \bigr)^\top.
    \end{aligned}
\end{equation}
This gives the weak regression problem
\begin{equation}
    B\approx\proj(\vc\theta)\Xi,
    \label{eq:weak_matrix}
\end{equation}
where $B\in\R^{K\times d}$, $\proj(\vc\theta)\in\R^{K\times J}$, and $K=N_aK_0$ is the total number of weak-form observations.

\subsection{Coefficient and parameter fitting}
The weak regression problem \eqref{eq:weak_matrix} is linear in the coefficients $\Xi$ and nonlinear in the shape parameters $\vc\theta$.
Thus, we can apply variable projection \cite{golub1973,Golub2003,o2013} to efficiently solve the system.
To do this, we first consider the optimization problem
\begin{equation}
    \min_{\Xi\in\R^{J\times d},\ \vc\theta\in\Theta}
    \|B-\proj(\vc\theta)\Xi\|^2,
    \label{eq:joint_opt}
\end{equation}
where $\Theta$ contains the admissible parameter bounds.

For fixed shape parameters $\vc\theta$, the optimal linear coefficients are given by
\begin{equation}
    \Xi^*(\vc\theta) := \argmin_{\Xi} \|B-\proj(\vc\theta)\Xi\|^2.
    \label{eq:ls}
\end{equation}
A minimum-norm solution to \eqref{eq:ls} is
\begin{equation}
    \Xi^*(\vc\theta)
    =
    \proj(\vc\theta)^+ B,
    \label{eq:ls_solution}
\end{equation}
where $+$ denotes the Moore--Penrose pseudoinverse.
Substituting \eqref{eq:ls_solution} into \eqref{eq:joint_opt} eliminates the linear coefficients from the nonlinear optimization problem, and we obtain the variable projection problem
\begin{equation}
        \hat{\vc{\theta}}
        =
        \argmin_{\vc\theta\in\Theta}
        \|B-\proj(\vc\theta)\Xi^*(\vc\theta)\|^2\\
        =
        \argmin_{\vc\theta\in\Theta}
        \|
        (I-\proj(\vc\theta)\proj(\vc\theta)^+)B
        \|^2.
    \label{eq:varpro}
\end{equation}

Thus, we reduce the dimension of the nonlinear optimization problem from $Jd+p$ to $p$.
At each trial value of $\vc\theta$, we construct the weak library matrix and solve the linear least-squares problem \eqref{eq:ls}.
We use the resulting residual to update the nonlinear parameters through a bounded trust-region least-squares solver \cite{branch1999}, as implemented in SciPy.
Variable projection does not guarantee convergence to the global minimum, so we consider multiple initial values for the shape parameters.

\paragraph{Sparse regression.}
The variable projection problem \eqref{eq:varpro} provides an initial estimate of the nonlinear shape parameters but does not promote sparsity in the coefficient matrix $\Xi$.
To identify the active library functions, we hold $\hat{\vc\theta}$ fixed and apply sequential thresholded least squares (STLS) to the weak regression problem.
First, we scale the columns of $G(\hat{\vc\theta})$ and the weak targets $B$ by their respective root mean square (RMS) values to account for differences in magnitude among the library functions and governing equations.
Starting from a least-squares solution on the full library, we set coefficients with scaled magnitudes below a threshold $\tau$ to zero and refit the remaining coefficients.
We repeat this procedure until the active sets no longer change.

Since the initial shape parameters were estimated using the full candidate library, they may no longer be optimal after removing inactive functions.
Let $\mathcal{S}_i$ denote the set of active library indices for equation $i$, and let $B_{:i}$ denote column $i$ of $B$.
We refine the nonlinear shape parameters by solving the restricted variable projection problem
\begin{equation}
    \min_{\vc\theta\in\Theta}
    \sum_{i=1}^{d}
    \|B_{:i}-G_{\mathcal{S}_i}(\vc\theta)\hat{\vc\xi}_i(\vc\theta)\|^2,
    \label{eq:sparse_varpro}
\end{equation}
where
\begin{equation}
    \hat{\vc\xi}_i(\vc\theta)=G_{\mathcal{S}_i}(\vc\theta)^+B_{:i},
\end{equation}
and $G_{\mathcal{S}_i}$ contains only the active library columns for equation $i$.
Thus, we refine both the linear coefficients and nonlinear shape parameters while preserving the sparsity pattern identified by STLS.

As illustrated in Figure \ref{fig:wsindyPL_schema}, refining the shape parameters may reduce the magnitude of some of the remaining coefficients, allowing us to further sparsify the model.
We therefore alternate between STLS and restricted variable projection until the active sets no longer change or a prescribed iteration limit is reached, without reintroducing previously removed functions.
Since the optimal sparsity threshold is not known a priori, we repeat this procedure for several values of $\tau$.
This yields candidate models with different levels of sparsity, from which we select a model based on its validation accuracy and complexity, as described in the following section.

\subsection{Validation and model selection}
\label{sec:selection}

Model selection in sparse regression requires a balance between the accuracy and complexity of the recovered equations \cite{Brunton2016,mangan2017}.
Different values of the sparsity threshold $\tau$ may produce models with similar training errors but different active library functions.
Furthermore, a low weak-form training error does not necessarily imply accurate predictions on unseen initial conditions from the recovered ODEs.
Therefore, we select our models based on their prediction accuracy on independent validation trajectories and their complexity.

To assess prediction accuracy, we initialize the recovered ODEs at several observed states along the validation trajectories and integrate them over a fixed time horizon.
Let $N_v$ denote the total number of predicted snapshots over all validation windows, excluding the initial states.
We compute the scaled validation root mean square error (RMSE) between a true trajectory $\vc a$ and our approximation $\hat{\vc a}$,
\begin{equation}
    s=\left(
        \frac{1}{dN_v}\sum_{\text{predicted snapshots}} \|\hat{\vc a}(t)-\vc a(t)\|^2
        \right)^{1/2},
    \label{eq:score}
\end{equation}
where the states are in the scaled coordinates used by the numerical solver.
All candidate models use the same validation trajectories and integration settings.

Since several models may achieve similar validation errors, we define a model as \emph{competitive} if its validation score satisfies
\begin{equation}
    s\leq(1+\rho)s_{\min}+\eta s_0,
    \qquad \rho=0.05, \quad \eta=10^{-6},
    \label{eq:competitive_rule}
\end{equation}
where $s_{\min}$ is the lowest validation score among the candidate models and $s_0$ is the score of the zero vector field.
The relative tolerance $\rho$ permits small differences in validation error, while the term $\eta s_0$ provides an absolute tolerance when $s_{\min}$ is near numerical precision.

Among the competitive models, we select the model with the lowest complexity, defined as
\begin{equation}
    C=\|\Xi\|_0+n_\theta+n_{\mathrm{lit}},
    \label{eq:complexity}
\end{equation}
where $\|\Xi\|_0$ counts the active coefficients and $n_\theta$ counts the nonlinear shape parameters.
The value $n_{\mathrm{lit}}$ counts distinct numerical constants in the active library functions, excluding 0, 1, and integer exponents.
For example, $\exp(-0.5a_1)$ and $a_1^{1.2}$ each contain one such constant, while $a_1^2/(1+a_1^2)$ contains none.
This penalty will be particularly useful for our LLM discovery loop, to discourage the LLM from placing fitted numerical values from previous rounds directly into a term.
We use the validation error to break ties between competitive models of equal complexity.
This selection procedure is also used to compare models obtained from different candidate libraries, as we will do in LLM-wSINDy-PL.

\section{Numerical evaluation of wSINDy-PL}
\label{sec:numerical}

Before introducing LLM-guided library discovery, we evaluate the numerical performance of wSINDy-PL for several user-provided candidate libraries.
Our objective is to determine how accurately and efficiently wSINDy-PL identifies the governing equations from parameterized libraries.
We then assess whether supplying the correct functional forms is sufficient for accurate equation discovery.

\paragraph{Symbolic recovery.}
We consider an equation recovered if its functional form matches the true reference equation after simplifying.
We also require that the predicted model's nonzero coefficients and nonlinear shape parameters agree with the reference equation within a relative tolerance of 5\%.
A system is recovered only if every equation in the system is recovered.
Before evaluating symbolic recovery, we remove terms from the recovered equations whose coefficients have magnitudes below a truncation threshold $\tau_{\mathrm{eval}}$.
This has little effect on SINDy models, but will affect our LLM baselines later which do not inherently enforce sparsity.

Accuracy of polynomial equations can easily be verified deterministically using SymPy.
Since nonpolynomial functions may have several algebraically equivalent representations, as in \cite{Abhyankar2026} we use GPT-6-Luna to assess the equivalence of all recovered nonpolynomial equations which fail our deterministic checks.
The evaluator receives only the reference and recovered equations, the state variables, and the coefficient tolerances.
We then numerically verify the parameter agreement using the coefficient pairs returned by the LLM.
The evaluator prompt is provided in Appendix~\ref{app:evaluator}.
We also manually checked the LLM results for recovered equations, and found that the evaluator was consistently correct in determining the equivalence of nonpolynomial functions.

\paragraph{RHS accuracy.} In addition to symbolic recovery, we compute the relative error in the recovered right-hand side (RHS) vector field,
\begin{equation}
    \eps_{\mathrm{RHS}}=\|\hat F-F\|\|F\|^{-1},
    \label{eq:rhs_error}
\end{equation}
where $F,\hat F\in\R^{N_{\mathrm{test}}\times d}$ contain the true and predicted vector fields evaluated on our test trajectories.
A small RHS error indicates that the recovered equations accurately approximate the dynamics over the observed region of the state space, but does not necessarily imply symbolic recovery.

\subsection{Comparison with parameterized SINDy baselines}
\label{sec:parameterized_comparison}

\begin{table}[t]
\centering
\begin{threeparttable}
\caption{Numerical comparison of parameterized SINDy baselines.
Recovery counts use $\tau_{\mathrm{eval}} = 10^{-4}$. Times are medians per system.
All methods use the same candidate libraries within each benchmark.
ADAM-SINDy recovery is mean $\pm$ sample standard deviation over five independent initializations.
\textbf{Bold} indicates the best value in each column and any mean within one standard deviation of that entry.}
\label{tab:parameterized_comparison}
\setlength{\tabcolsep}{5pt}
\begin{tabular}{@{}llrrrrrr@{}}
\toprule
& & \multicolumn{3}{c}{ADAM-SINDy benchmark} & \multicolumn{3}{c}{ODEBench} \\
\cmidrule(lr){3-5}
\cmidrule(lr){6-8}
Method & Form 
& \makecell{Equations \\ (/9)}
& \makecell{Systems \\ (/4)}
& \makecell{Time \\ (s)}
& \makecell{Equations \\ (/43)}
& \makecell{Systems \\ (/26)}
& \makecell{Time \\ (s)} \\
\midrule
ADAM-SINDy & Strong & $7.8\pmn{0.8}$ & $2.8\pmn{0.8}$ & $225.22^\dagger$ & $8.0\pmn{1.7}$ & $2.8\pmn{1.3}$ & $14.49^\dagger$ \\
SR3 & Strong & $4$ & $2$ & $404.60$ & $24$ & $15$ & $17.85$ \\
SR3 & Weak & $4$ & $2$ & $158.21$ & $27$ & $15$ & $40.72$ \\
\midrule
SINDy-PL (ours) & Strong & $\mathbf{8}$ & $\mathbf{3}$ & $16.99$ & $36$ & $22$ & $\mathbf{0.42}$ \\
wSINDy-PL (ours) & Weak & $7$ & $\mathbf{3}$ & $\mathbf{12.35}$ & $\mathbf{42}$ & $\mathbf{25}$ & $\mathbf{0.42}$ \\
\bottomrule
\end{tabular}
\begin{tablenotes}[flushleft]
\footnotesize
\item $^\dagger$ ADAM-SINDy fitting times are calculated on CPU.
\end{tablenotes}
\end{threeparttable}
\end{table}

We compare wSINDy-PL with two existing SINDy methods that use parameterized libraries.
ADAM-SINDy \cite{viknesh2026} uses a parameterized master library and jointly optimizes the linear coefficients, nonlinear shape parameters, and sparsity weights using the ADAM optimizer \cite{Kingma2014}.
\citet{champion2020} use sparse relaxed regularized regression (SR3) to identify governing equations with unknown nonlinear library parameters.

ADAM-SINDy uses iterative gradient-based optimization for both the linear coefficients and nonlinear shape parameters, rather than exploiting the linear structure of the regression problem.
The released implementation of parameterized SR3 exploits this linear structure through variable projection, but introduces a relaxation penalty and an auxiliary coefficient matrix to promote sparsity.
In contrast, wSINDy-PL uses unregularized variable projection to estimate the nonlinear parameters, and STLS to sparsify the active library functions.
This separates the initial nonlinear parameter estimation from sparsity promotion, and removes the need for a relaxation parameter.

The implementations of ADAM-SINDy and parameterized SR3 both use strong-form regression.
We therefore also consider a strong-form version of wSINDy-PL, where we replace the weak regression system in \eqref{eq:weak_matrix} with the corresponding strong regression system.
Additionally, we extend SR3 to the weak formulation.

\paragraph{Benchmarks.}
We consider two sets of benchmark problems.
The first consists of four autonomous ODE systems from the ADAM-SINDy study \cite{viknesh2026}, which contain nine scalar equations.
These systems include a periodically damped oscillator, Arnold--Beltrami--Childress (ABC) flow, a modified Van der Pol oscillator, and a chemical kinetics model (benchmark equations are provided in Appendix \ref{app:parameterized_benchmarks}).
Our experiments use the original training trajectories and parameterized master libraries from the released ADAM-SINDy implementation \cite{viknesh2026}.
These libraries are over-parameterized with many nonlinear candidate functions, with each library containing between 21 and 40 candidate functions.

Our second benchmark consists of the 26 nonpolynomial systems from ODEBench \cite{dAscoli2024}.
The reference equations for all 63 ODEBench systems are provided in Appendix~\ref{app:odebench_equations}.
For each system, we generate 8 trajectories from different initial conditions, with 501 equally spaced snapshots on $t\in[0,10]$.
Four of these trajectories are used for training, two are used for validation, and the remaining two are used for testing.
For each system, we construct an oracle library that contains all of the correct functional forms in addition to all polynomial monomials of total degree at most two.
For example, models may receive the library $[1, a_1,a_2,a_1 a_2,a_1^2, a_2^2, e^{-\theta a_1}]$, where $\theta$ must be estimated from our data.
We include all terms up to second-order polynomials to ensure that some irrelevant functions are present in the library.
However, compared to the master libraries in the ADAM-SINDy benchmark, these libraries contain relatively few irrelevant functions.

\paragraph{Results.}
Table~\ref{tab:parameterized_comparison} reports the symbolic recovery and computational cost of the parameterized sparse regression methods.
On its original benchmark, ADAM-SINDy recovers an average of 7.8 of the nine equations over 5 different initializations of the sparsity matrix.
Although one seed recovered all four systems, the other four initializations failed on at least one system, indicating some sensitivity to initialization of the sparsity weights.
SINDy-PL and wSINDy-PL both recover the periodically damped oscillator, ABC flow, and modified Van der Pol oscillator, but they miss some equations in the chemical kinetics problem.
Both strong- and weak-form SR3 recover the periodically damped oscillator and modified Van der Pol oscillator, but fail to recover ABC flow and chemical kinetics.

The differences between methods are larger on our ODEBench examples.
On average, ADAM-SINDy only recovers eight of the 43 equations, despite having access to the correct functional forms.
Strong- and weak-form SR3 recover 24 and 27 equations, respectively.
In comparison, SINDy-PL recovers 36 equations, while wSINDy-PL recovers 42 equations and 25 of the 26 systems.

SINDy-PL and wSINDy-PL also require less computational time than the tested ADAM-SINDy and SR3 configurations.
On ODEBench, both methods have a median fitting time of approximately 0.42 seconds per system, compared to 14.49 seconds for ADAM-SINDy and 17.85 and 40.72 seconds for strong- and weak-form SR3.
We note that ADAM-SINDy was run on a CPU, and would likely be much faster on a GPU.

\paragraph{Examining wSINDy-PL failures.}
The two systems that wSINDy-PL fails to recover illustrate distinct challenges in parameterized sparse regression.
The first is the chemical kinetics system from the ADAM-SINDy benchmark, given by
\begin{equation*}
        \dot a_1 = 0.1-0.07a_1\exp(1.015a_2), \qquad \dot a_2 = -a_2+a_1\exp(1.025a_2).
\end{equation*}
Using a master library of 21 candidate functions, wSINDy-PL recovers the equations
\begin{equation*}
        \dot a_1 \approx g_1(a_1)-0.07a_1\exp(1.015a_2), \qquad \dot a_2 \approx g_2(a_1)-a_2+a_1\exp(1.025a_2),
\end{equation*}
where
\begin{equation*}
    \begin{aligned}
        g_1(a_1) &=
        -0.0413+0.5788a_1 - 1.0999\sin(a_1)+0.4471\cos(a_1) -0.3058\exp(-2.2146a_1)\\
        &\quad
        +0.2521a_1\sin(a_1)+0.2799a_1\cos(a_1) -0.4360a_1\exp(-1.6547a_1),
    \end{aligned}
\end{equation*}
and
\begin{equation*}
    \begin{aligned}
        g_2(a_1) &=
        35.8416+20.0515a_1 -8.1202\sin(a_1)-18.6019\cos(a_1) -17.2397\exp(0.9985a_1)\\
        &\quad
        -4.8553a_1\sin(a_1)+1.0958a_1\cos(a_1)+4.1865a_1\exp(0.9908a_1).
    \end{aligned}
\end{equation*}
Although wSINDy-PL accurately recovers the coefficients and shape parameters of the exponential functions involving $a_2$, it approximates $g_1(a_1)=0.1$ and $g_2(a_1)=0$ using several irrelevant library functions.
So, despite achieving a relative training RHS error of $2.19\times10^{-7}$, our recovered system contains 19 active coefficients, compared to four in the reference system.
This illustrates the difficulty of sparse regression with large libraries containing redundant functions, and motivates our use of targeted candidate libraries proposed by LLMs later.

The second failure is Case 056 from ODEBench, given by
\begin{equation*}
    \dot a_1=0.4a_1-\frac{0.4}{95}a_1^2 -\frac{a_1^2}{1+a_1^2}.
\end{equation*}
Using a library of only four candidate functions, wSINDy-PL recovers
\begin{equation*}
    \begin{aligned}
        \dot a_1 &\approx
        0.4a_1-0.0042a_1^2 -\frac{0.4920a_1^2}{2.0434+a_1^2}-0.5080.
    \end{aligned}
\end{equation*}
For our data, the training observations satisfy $37.62\leq a_1\leq90.54$, over which the rational function is nearly constant.
Consequently, the rational and constant library functions are nearly linearly dependent, and the library is poorly conditioned.
We note that every baseline failed to recover this equation.

These two examples highlight the importance of both library construction and data coverage.
Large candidate libraries can introduce redundant functions that hinder sparse regression, while insufficiently informative observations can make equation recovery difficult even with a small library containing the correct functional forms.

\subsection{Recovery from noisy observations}
\label{sec:noisy_oracle}

\begin{figure}[t]
    \centering
    \includegraphics[width=0.9\linewidth]{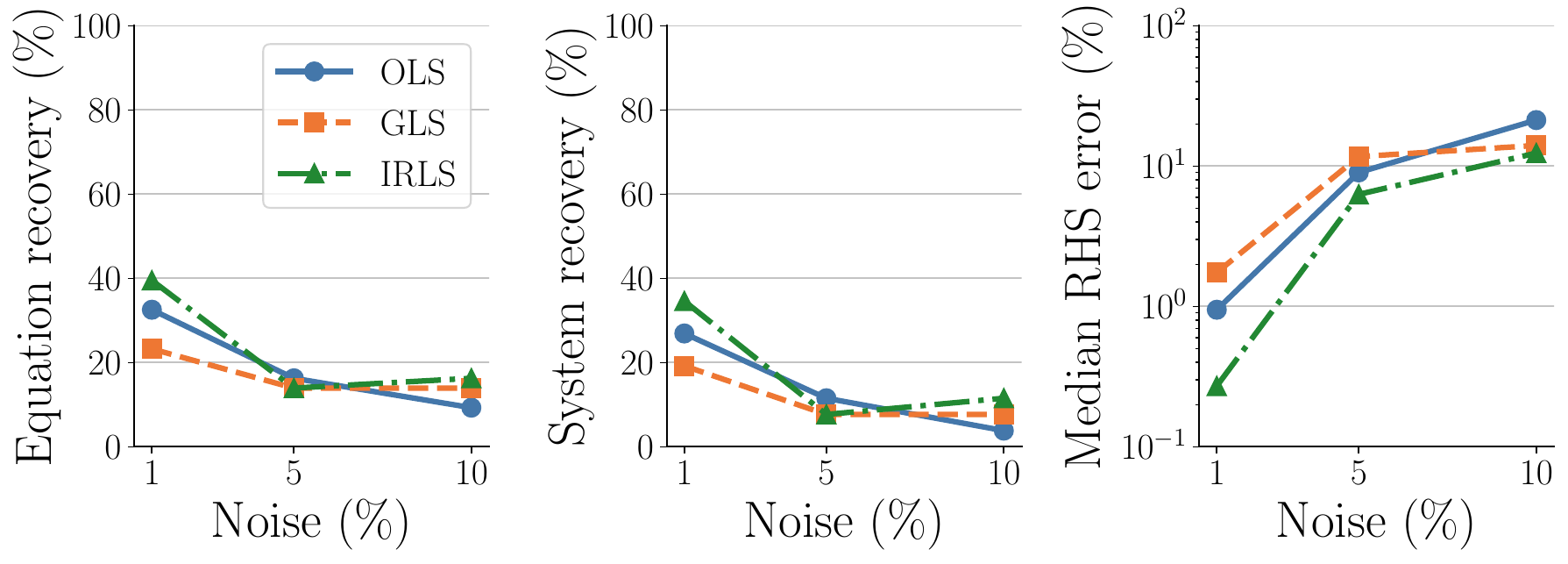}\\
    \caption{Recovery from noisy observations applying wSINDy-PL with oracle libraries to the 26 nonpolynomial systems in ODEBench, using different least-squares approaches.
    All methods use the same candidate libraries, sparsity thresholds, and validation-based model selection.
    Without noise, wSINDy-PL recovers 42 of the 43 equations and 25 of the 26 systems.
    }
    \label{fig:noisy_oracle}
\end{figure}

Next we examine wSINDy-PL's ability to recover governing equations from noisy state observations.
We again use all 63 systems from ODEBench, including 37 polynomial systems with 74 scalar equations and 26 nonpolynomial systems with 43 scalar equations.
For each system, we use an oracle library constructed as described in Section~\ref{sec:parameterized_comparison}.

We add independent Gaussian noise to the training and validation observations,
\begin{equation}
    \vc y(t)=\vc a(t)+\vc\epsilon(t),
    \qquad
    \epsilon_i(t)\sim\mathcal{N}(0,\sigma_i^2),
\end{equation}
where we set $\sigma_i$ to $1\%$, $5\%$, or $10\%$ of the root mean square (RMS) value of state $i$ in the clean training data.
The initial observation of each trajectory is always assumed perfect, and the test observations do not have noise added.

The ordinary least-squares (OLS) formulation \eqref{eq:joint_opt} does not account for correlations between weak residuals, which arise due to our overlapping test functions.
Furthermore, measurement noise affects both the weak targets and the evaluated library functions.
These difficulties have been addressed in weak-form parameter estimation through covariance-weighted regression \cite{Bortz2023, Messenger2021}.
Thus, we consider generalized least squares (GLS) \cite{Messenger2021} and iteratively reweighted least squares (IRLS) \cite{Bortz2023} with wSINDy-PL.
Each method uses the same variable projection and STLS procedure described in our formulation.
However, OLS assigns equal weight to the weak residuals, GLS accounts for the covariance of the weak targets, and IRLS updates the residual covariance using the Jacobian of the fitted vector field.
We describe the full formulations in Appendix~\ref{app:weighted_regression}.

In the presence of measurement noise, larger sparsity thresholds may be necessary to remove irrelevant library functions.
Following the threshold range considered in \cite{Messenger2021}, we consider 51 logarithmically spaced thresholds, $\tau\in\left\{10^{-5+j/10}\right\}_{j=0}^{50}$.
For each of our three regression formulations, we fit a candidate model at each threshold and select the final model using the validation criterion in Section~\ref{sec:selection}.

\paragraph{Results.}
For polynomial systems, wSINDy-PL reduces to wSINDy as there are no shape parameters. 
Thus, we leave discussion of polynomial systems to Appendix~\ref{app:breakdown}.
As expected, IRLS achieves the highest recovery rates for polynomial systems and the accuracy slowly degrades as we add stronger noise.

Figure~\ref{fig:noisy_oracle} compares OLS, GLS, and IRLS for nonpolynomial systems.
Recovery of nonpolynomial systems is far more difficult, and the results degrade with even small noise.
At $1\%$ noise, IRLS is the most accurate method but only recovers $39.5\%$ of the nonpolynomial equations and $34.6\%$ of the nonpolynomial systems, despite achieving a median test RHS error of only $0.271\%$.
This is particularly notable, as the same libraries symbolically recover 25 of the 26 nonpolynomial systems (96\%) on clean data.
So, even with nearly optimal libraries, recovery of nonpolynomial systems under small noise becomes quite difficult.
This is due to potential fitting errors in the shape parameters, which is not addressed by the weak form. 
We make this observation rigorous in the next section.

\section{Analysis of noisy nonpolynomial recovery}
\label{sec:nonpoly_analysis}

\begin{figure}[t]
    \centering
    \includegraphics[width=0.9\linewidth]{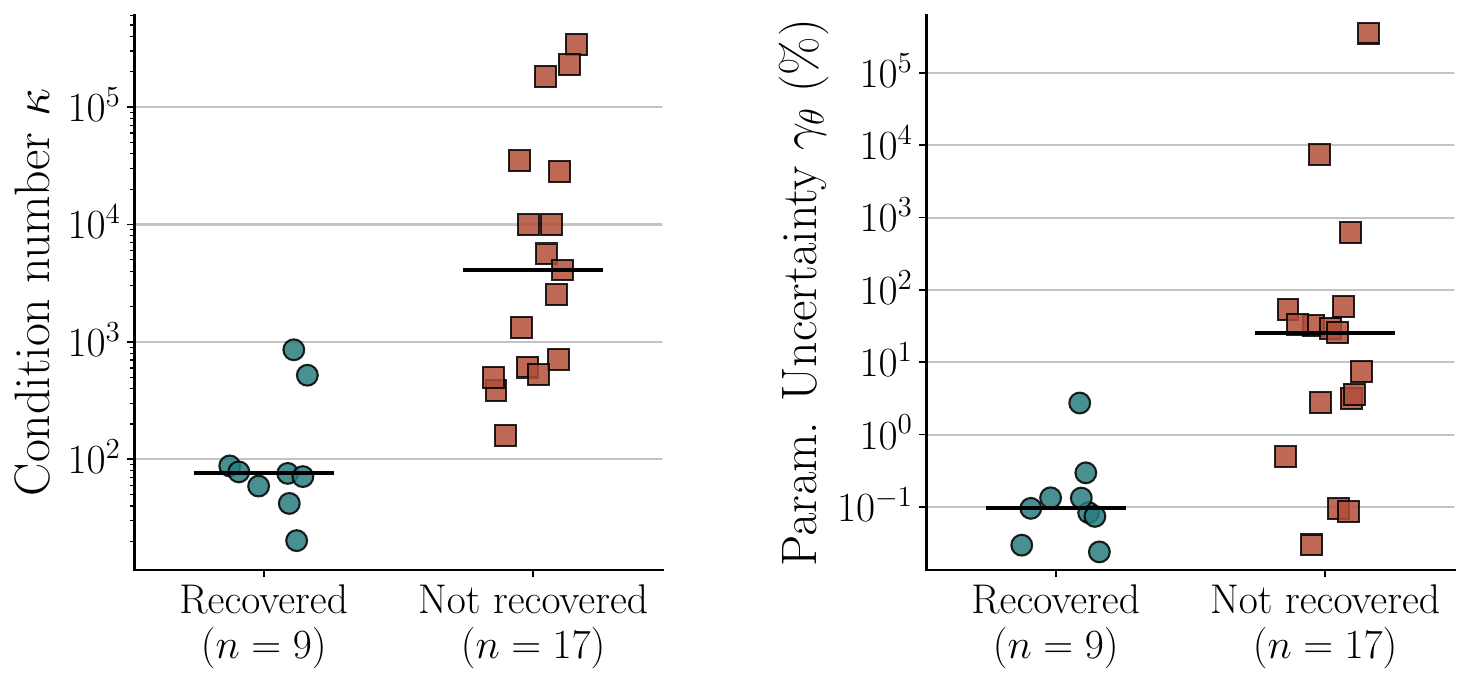}\\
    \caption{Library conditioning and nonlinear parameter sensitivity for the 26 nonpolynomial ODEBench systems, grouped according to whether wSINDy-PL with IRLS recovers the governing equations at $1\%$ measurement noise.
    Each marker represents one system, and the horizontal black lines indicate the group medians.
    The condition number $\kappa$ is computed using the full candidate library, while parameter uncertainty $\gamma_\theta$ uses only the correct active library functions.
    }
    \label{fig:noise_conditioning}
\end{figure}
The use of weak forms makes SINDy remarkably robust to noise for polynomial systems \cite{Messenger2021,Messenger2021a}.
However, wSINDy-PL struggles to recover nonpolynomial systems even under small noise.
We rigorously explore these failures below.

\paragraph{Identifiability of nonlinear parameters.}
To better understand the failures of wSINDy-PL for nonpolynomial cases, we examine local sensitivity of the variable projection problem.
Let $\mathcal{S}_i$ denote the set of active library indices for equation $i$.
For a fixed set of active library functions, we write the weak regression problem in vector form,
\begin{equation}
    \vc b=M(\vc\theta)\vc c,
    \label{eq:vector_regression}
\end{equation}
where $\vc b=\operatorname{vec}(B)$ and $\vc c\in\R^m$ contains the active linear coefficients, ordered by equation, with $m=\sum_{i=1}^d |\mathcal{S}_i|$.
The corresponding regression matrix is
\begin{equation}
    M(\vc\theta)=\operatorname{blkdiag}\left(
    \proj_{\mathcal{S}_1}(\vc\theta),\ldots,\proj_{\mathcal{S}_d}(\vc\theta)
    \right)\in\R^{Kd\times m},
\end{equation}
where $\operatorname{vec}$ stacks the columns of a matrix and $\operatorname{blkdiag}$ constructs a block diagonal matrix.
In this section, $\vc\theta\in\R^p$ contains only the shape parameters associated with the active library functions, with corresponding admissible set $\Theta$.

Suppose that the clean regression problem admits an exact solution $\vc b^\star=M(\vc\theta^\star)\vc c^\star$.
We denote $M^\star=M(\vc\theta^\star)$ and define
\begin{equation}
    H^\star=\left( 
    \frac{\partial M}{\partial\theta_1}(\vc\theta^\star)\vc c^\star, \ldots, \frac{\partial M}{\partial\theta_p}(\vc\theta^\star)\vc c^\star
    \right),
\end{equation}
which describes the sensitivity of the regression problem to changes in the nonlinear parameters.
However, since variable projection allows the linear coefficients to vary with the nonlinear parameters, changes in the linear coefficients may compensate for changes in the nonlinear parameters.
Thus, the relevant sensitivity for wSINDy-PL is given by
\begin{equation}
    S^\star = (I-M^\star(M^\star)^+)H^\star=(I-P^\star)H^\star,
    \label{eq:projected_sensitivity}
\end{equation}
where $P^\star=M^\star(M^\star)^+$ is the orthogonal projector onto the column space of $M^\star$.
We characterize the sensitivity of fitting parameterized libraries in the following theorem.

\begin{theorem}[Local parameter sensitivity]
\label{prop:shape_sensitivity}
Suppose that $M$ is sufficiently smooth, $\vc\theta^\star$ is an interior point of $\Theta$, and that both $M^\star$ and $S^\star$ have full column rank.
Consider perturbations to the regression problem~\eqref{eq:vector_regression} given by
\begin{equation}
    \widetilde{\vc b}=\vc b^\star+\delta\vc b, \qquad \widetilde{M}=M+\delta M.
\end{equation}
Let $\delta=\|\delta\vc b\|+\|\delta M\|_{C^2}$, where $\|\cdot\|_{C^2}$ denotes the supremum norm over a compact neighborhood of $\vc\theta^\star$, including all partial derivatives up to second order.
We define the effective perturbation as
\begin{equation}
    \vc e := \delta\vc b-\delta M(\vc\theta^\star)\vc c^\star.
    \label{eq:effective_perturbation}
\end{equation}
For sufficiently small $\delta$, the following results hold:

\begin{enumerate}
    \renewcommand{\labelenumi}{(\roman{enumi})}
    \item The perturbed regression problem
    \begin{equation}
        \min_{\vc c\in\R^m,\ \vc\theta\in\Theta}
        \|\widetilde{\vc b}-\widetilde{M}(\vc\theta)\vc c\|^2
    \end{equation}
    admits a unique local minimizer $(\hat{\vc c},\hat{\vc{\theta}})$ in a neighborhood of the clean regression problem's solution $(\vc c^\star,\vc\theta^\star)$.

    \item The errors in the nonlinear shape parameters and linear coefficients satisfy
    \begin{align}
        \Delta\vc\theta
        &= (S^\star)^+\vc e+\mathcal{O}(\delta^2),
        \label{eq:theta_expansion}\\
        \Delta\vc c
        &= (M^\star)^+\vc e
        -(M^\star)^+H^\star(S^\star)^+\vc e
        +\mathcal{O}(\delta^2),
        \label{eq:coefficient_expansion}
    \end{align}
    where $\Delta\vc\theta=\hat{\vc\theta}-\vc\theta^\star$ and $\Delta\vc c=\hat{\vc c}-\vc c^\star$.
    Consequently, the error in the nonlinear shape parameters satisfies
    \begin{equation}
        \|\hat{\vc{\theta}}-\vc\theta^\star\|
        \leq
        \frac{\|(I-P^\star)\vc e\|}
        {\sigma_{\min}(S^\star)}
        +\mathcal{O}(\delta^2),
        \label{eq:shape_error_bound}
    \end{equation}
    and the error in the linear coefficients satisfies
    \begin{equation}
        \|\hat{\vc c}-\vc c^\star\|
        \leq
        \frac{1}{\sigma_{\min}(M^\star)}
        \left(1+\frac{\|H^\star\|_2}{\sigma_{\min}(S^\star)}\right)
        \|\vc e\|
        +\mathcal{O}(\delta^2),
        \label{eq:coefficient_error_bound}
    \end{equation}
    where $\sigma_{\min}$ denotes the smallest singular value and $\|\cdot\|_2$ denotes the matrix spectral norm.
\end{enumerate}
\end{theorem}

\begin{proof}
    The proof is given in Appendix~\ref{app:identifiability_proofs}.
\end{proof}

Theorem~\ref{prop:shape_sensitivity} illustrates an important distinction between regression with fixed and parameterized libraries.
From \eqref{eq:coefficient_expansion}, we see that the error in the linear coefficients consists of both error inherent in the linear regression problem with fixed library matrix $M^\star$, and additional error arising from estimation of the nonlinear shape parameters through the sensitivity matrices $H^\star$ and $S^\star$.
In particular, when changes in the nonlinear parameters can be compensated for by changes in the linear coefficients, $\sigma_{\min}(S^\star)$ becomes small.
Thus, even with a well-conditioned library matrix, we may obtain large errors in both the nonlinear parameters and linear coefficients.

To further examine the effect of estimating the nonlinear parameters,
we consider the covariance of the coefficient errors under measurement noise.
Assuming the effective perturbation $\vc e$ has positive definite covariance
$\Sigma_e$, we transform the regression problem using
\begin{equation}
    \bar M^\star=\Sigma_e^{-1/2}M^\star,
    \qquad
    \bar H^\star=\Sigma_e^{-1/2}H^\star,
\end{equation}
such that the transformed perturbation
$\bar{\vc e}=\Sigma_e^{-1/2}\vc e$ has unit covariance.
Analogously to \eqref{eq:projected_sensitivity}, we define the projected sensitivity matrix
\begin{equation}
    \bar S^\star=(I-\bar M^\star(\bar M^\star)^+)\bar H^\star.
\end{equation}
We also define $D^\star=(\bar M^\star)^+\bar H^\star$, which characterizes how changes in the nonlinear parameters affect the linear coefficients.
We formalize the effect of nonlinear parameter estimation on coefficient uncertainty in the following corollary.

\begin{corollary}[Coefficient uncertainty]
\label{cor:coefficient_uncertainty}
Under the assumptions of Theorem~\ref{prop:shape_sensitivity}, consider the covariance-weighted regression problem
\begin{equation}
    \min_{\vc c\in\R^m,\ \vc\theta\in\Theta}
    \|\Sigma_e^{-1/2}(\widetilde{\vc b}-\widetilde{M}(\vc\theta)\vc c)\|^2,
\end{equation}
where $\Sigma_e=\operatorname{Cov}(\vc e)$ is fixed and positive definite.
Let $(\hat{\vc c},\hat{\vc\theta})$ denote the local minimizer near $(\vc c^\star,\vc\theta^\star)$.
Using the first-order perturbation of $\Delta\vc c=\hat{\vc c}-\vc c^\star$, the covariance of the linear coefficient errors is approximated by
\begin{equation}
    \Sigma_c:=\operatorname{Cov}(\Delta\vc c)
    \approx ((\bar M^\star)^\top\bar M^\star)^{-1}
    +D^\star((\bar S^\star)^\top\bar S^\star)^{-1}(D^\star)^\top.
    \label{eq:coefficient_covariance}
\end{equation}
\end{corollary}

\begin{proof}
    The proof is given in Appendix~\ref{app:coefficient_uncertainty_proof}.
\end{proof}

The first term in \eqref{eq:coefficient_covariance} is the coefficient covariance obtained when the nonlinear shape parameters are known, while the second term accounts for the additional uncertainty arising from estimation of these shape parameters.
Since the second term is positive semidefinite, uncertainty in the nonlinear parameters adds to the uncertainty inherent in the linear regression problem.
The magnitude of this additional uncertainty depends on both the sensitivity of the nonlinear parameters and their coupling to the linear coefficients through $D^\star$.

These results help explain why recovery of nonpolynomial systems may be more difficult than recovery of polynomial systems.
Even when the correct functional forms are included in the library, uncertainty in the nonlinear parameters can lead to uncertainty in the linear coefficients.
This can hinder identification of the correct library functions during sparse regression, even when the recovered vector field accurately approximates the observed dynamics.

An example of exact nonidentifiability arises in Case 041 of ODEBench, where the reference equation is $\dot a_1=0.032a_1\log(2.29a_1)$.
Suppose that the candidate library contains both $a_1$ and $a_1\log(\theta a_1)$.
We have the identity
\begin{equation*}
    a_1\log(\theta a_1)=a_1\log(a_1)+\log(\theta)a_1.
\end{equation*}
Thus, changes in the shape parameter can be exactly compensated for by changes in the coefficient of $a_1$.
When both functions are included in the regression problem, we have $S^\star=0$ and so the nonlinear shape parameter is not uniquely identifiable.
More generally, even in the absence of such an identity, changes in the linear coefficients may approximately compensate for changes in the nonlinear shape parameters over the observed region of the state space, as in Case 056 discussed in Section~\ref{sec:parameterized_comparison}.
In such cases, $S^\star$ may be nearly rank deficient, making estimation of the nonlinear shape parameters highly sensitive to measurement noise.

\paragraph{Analysis of ODEBench nonpolynomial recovery.}
To better understand the difficulty of recovering nonpolynomial systems under measurement noise, we consider two sources of error in our regression problem.
The first is the conditioning of the candidate library, which affects our ability to distinguish between library functions during sparse regression.
The second is the sensitivity of the nonlinear shape parameters to measurement noise, even when the correct active library functions are known.
For each of the 26 nonpolynomial systems in ODEBench, we compute both quantities using the clean training observations and reference parameter values.

We first compute the condition number $\kappa$ of the weak library matrix $G(\vc\theta^\star)$ after normalizing its columns.
We use the full candidate library, including the inactive functions, since these functions may affect the accuracy of sparse regression.

Next, we seek to estimate the uncertainty in the nonlinear shape parameters when the observations contain $1\%$ measurement noise.
To account for the magnitude and correlations of the perturbations induced by measurement noise, we approximate $\Sigma_e$ using the first-order residual covariance $\Sigma_r^\star$ from WENDy \cite{Bortz2023}, evaluated at the reference solution for $1\%$ measurement noise (see Appendix~\ref{app:weighted_regression}).

Since the magnitudes of the shape parameters may differ considerably, we consider their relative errors
\begin{equation}
    z_j=\frac{\hat{\theta}_j-\theta_j^\star}{\theta_j^\star},
    \qquad j=1,\ldots,p,
\end{equation}
assuming that the reference parameters are nonzero.
Defining $D_\theta=\operatorname{diag}(\vc\theta^\star)$, we can write the parameter perturbation as $\Delta\vc\theta=D_\theta\vc z$.
The projected sensitivity matrix for relative parameter perturbations is then given by
\begin{equation}
    S_{\mathrm{rel}}^\star=\bar S^\star D_\theta.
\end{equation}
Applying \eqref{eq:theta_expansion} to the transformed regression problem in relative parameter coordinates gives
\begin{equation}
    \vc z\approx(S_{\mathrm{rel}}^\star)^+\bar{\vc e}.
\end{equation}
Since $\bar{\vc e}$ has approximately unit covariance, the covariance of the relative parameter errors is approximately
\begin{equation}
    \Sigma_z\approx((S_{\mathrm{rel}}^\star)^\top S_{\mathrm{rel}}^\star)^{-1},
\end{equation}
assuming that $S_{\mathrm{rel}}^\star$ has full column rank.

We therefore measure the uncertainty in the nonlinear parameters using
\begin{equation}
    \gamma_\theta=\sigma_{\min}(S_{\mathrm{rel}}^\star)^{-1},
    \label{eq:shape_uncertainty}
\end{equation}
which approximates the largest standard deviation of the relative parameter errors along any unit direction in parameter space.
Since $\gamma_\theta$ measures uncertainty in relative parameter values, we report it as a percentage.
For example, $\gamma_\theta=0.1$ indicates a standard deviation of $10\%$ along the most sensitive parameter direction under $1\%$ measurement noise.
We compute $\gamma_\theta$ using only the correct active library functions, allowing us to examine parameter uncertainty independently of sparse support identification.

Figure \ref{fig:noise_conditioning} compares the library condition numbers and nonlinear parameter sensitivities of nonpolynomial ODEBench systems when using wSINDy-PL with IRLS at $1\%$ measurement noise.
Both quantities are generally larger for the systems that we fail to recover.
In particular, the median nonlinear parameter sensitivity is $25.55\%$ for the unrecovered systems, compared to only $0.096\%$ for the recovered systems.
Thus, for many systems, even if we correctly identify the active library functions, the available observations may not be sufficiently informative to accurately estimate their nonlinear shape parameters.

While the distributions for recovered and unrecovered systems partially overlap, the systems with the largest condition numbers and nonlinear parameter sensitivities are never recovered.
These results suggest that the difficulty of recovering nonpolynomial systems under measurement noise arises from both the conditioning of the candidate library and the uncertainty associated with estimating the nonlinear shape parameters.

\section{LLMs for library discovery}
\label{sec:llmwSINDy-PL}

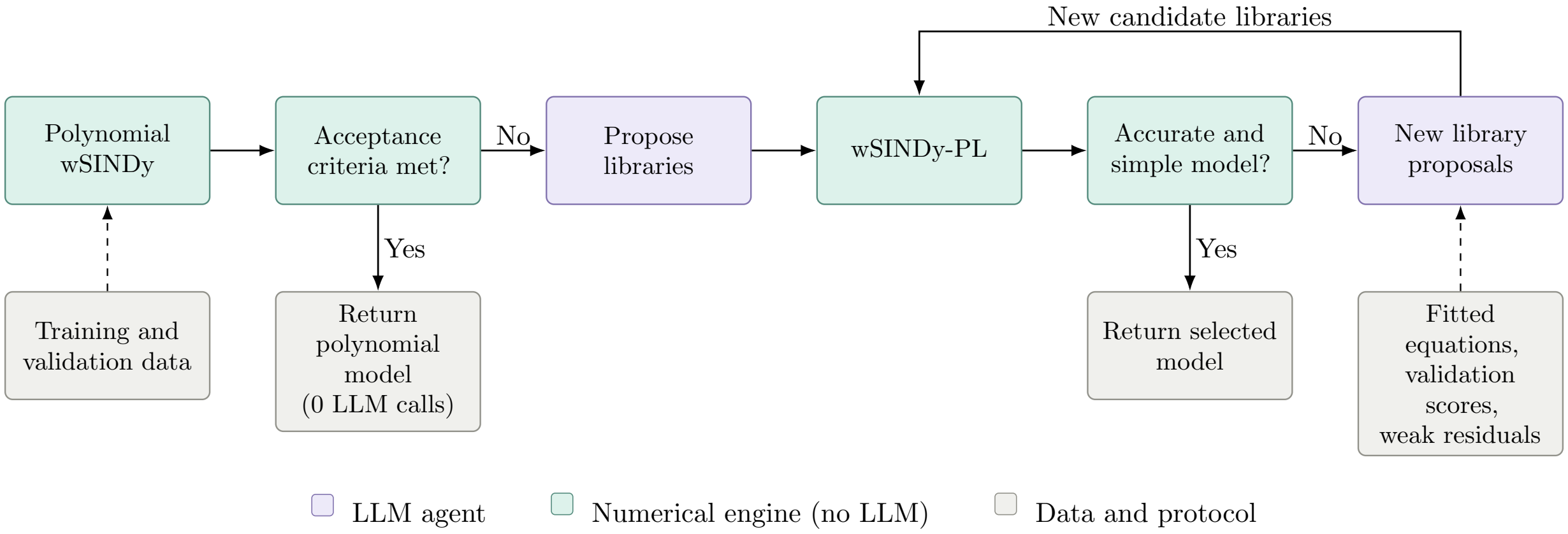
\begin{figure}[t]
\centering

\definecolor{numericalfill}{HTML}{DDF2EB}
\definecolor{numericaledge}{HTML}{548B7D}
\definecolor{llmfill}{HTML}{EDEAF9}
\definecolor{llmedge}{HTML}{8273AE}
\definecolor{datafill}{HTML}{F0F0ED}
\definecolor{dataedge}{HTML}{92928B}

\resizebox{0.98\linewidth}{!}{\begin{tikzpicture}[
    >=Latex,
    node distance=12mm and 9mm,
    every node/.style={font=\small},
    flowbox/.style={
        draw,
        rounded corners=3pt,
        align=center,
        inner sep=5pt,
        minimum height=15mm,
        text width=25mm,
        line width=0.6pt
    },
    numerical/.style={
        flowbox,
        fill=numericalfill,
        draw=numericaledge
    },
    llm/.style={
        flowbox,
        fill=llmfill,
        draw=llmedge
    },
    data/.style={
        flowbox,
        fill=datafill,
        draw=dataedge
    },
    flow/.style={->,line width=0.7pt},
    information/.style={->,dashed,line width=0.6pt},
     arrowlabel/.style={font=\normalsize,inner sep=2pt}
]

\node[numerical] (poly)
    {Polynomial\\wSINDy};

\node[numerical,right=of poly] (gate)
    {Acceptance\\criteria met?};

\node[llm,right=of gate] (rec)
    {Propose libraries};

\node[numerical,right=of rec] (fit)
    {wSINDy-PL};

\node[numerical,right=of fit] (gate2)
    {Accurate and simple model?};

\node[llm,right=of gate2] (search)
    {New library proposals};

\node[data,below=of poly] (input)
    {Training and\\validation data};

\node[data,below=of gate] (outpoly)
    {Return polynomial\\model\\(0 LLM calls)};

\node[data,below=of gate2] (out)
    {Return selected\\model};

\node[data,below=of search] (feedback)
    {Fitted equations,\\validation scores,\\weak residuals};

\draw[flow] (poly) -- (gate);
\draw[flow] (gate) -- node[arrowlabel,above]{No} (rec);
\draw[flow] (rec) -- (fit);
\draw[flow] (fit) -- (gate2);
\draw[flow] (gate2) -- node[arrowlabel,above]{No} (search);

\draw[flow] (gate) --
    node[arrowlabel,right]{Yes} (outpoly);

\draw[flow] (gate2) --
    node[arrowlabel,right]{Yes} (out);

\draw[flow]
    (search.north) -- ++(0,9mm)
    -| node[arrowlabel,pos=0.25,above]
    {New candidate libraries} (fit.north);

\draw[information] (input) -- (poly);
\draw[information] (feedback) -- (search);

\node[
    font=\normalsize,
    inner sep=0pt,
    anchor=north
] at ($(current bounding box.south)+(0,-5mm)$) {
    \tikz[baseline=-0.5ex]{
        \draw[fill=llmfill,draw=llmedge,rounded corners=1.5pt]
        (0,0) rectangle (3mm,3mm);
    }
    \ LLM agent
    \qquad
    \tikz[baseline=-0.6ex]{
        \draw[fill=numericalfill,draw=numericaledge,rounded corners=1.5pt]
        (0,0) rectangle (3mm,3mm);
    }
    \ Numerical engine (no LLM)
    \qquad
    \tikz[baseline=-0.6ex]{
        \draw[fill=datafill,draw=dataedge,rounded corners=1.5pt]
        (0,0) rectangle (3mm,3mm);
    }
    \ Data and protocol
};

\end{tikzpicture}}
\caption{Discovery workflow for LLM-wSINDy-PL.
The numerical engine first fits polynomial libraries and activates
LLM discovery only if the acceptance criteria are not met.
The LLM proposes parameterized libraries based on the polynomial
approximation and uses numerical feedback to refine or explore
alternative libraries.
Test observations and reference equations are withheld until
the selected model is frozen.}
\label{fig:workflow}
\end{figure}

Our results in Section \ref{sec:numerical} show that wSINDy-PL can recover nonpolynomial ODEs on clean data when given the correct nonpolynomial terms in the library.
However, proposing quality libraries remains a challenging problem, as we often do not know which functional forms to include.
To address this difficulty, we leverage LLMs to construct and iteratively refine parameterized libraries through an agentic loop.

Figure~\ref{fig:workflow} describes our agentic discovery loop.
At a high level, we provide the LLM with trajectory data and previous wSINDy-PL candidate terms.
Then, we evaluate the learned wSINDy-PL models, and feed this information back into the LLM to iteratively improve the proposed library.
We describe the details of our method below.

\subsection{LLM-guided library proposal}
\label{sec:agents}

To guide the LLM towards suitable library functions, we employ a discovery loop where the LLM receives numerical feedback from previously fitted models.
In particular, we compute the weak residual
\begin{equation}
    \vc r_k=B_{k:}^\top-\hat\Xi^\top\proj_{k:}(\hat{\vc{\theta}})^\top,
    \label{eq:residual}
\end{equation}
where $B_{k:}$ and $\proj_{k:}$ denote row $k$ of the weak target and library matrices, respectively.
Since each residual is associated with a test function rather than a single snapshot, we associate $\vc r_k$ with the weighted mean state
\begin{equation}
    \bar{\vc a}_k=\int_0^T\psi_k(t)\vc a(t)\ \id t,
    \label{eq:mean_state}
\end{equation}
where the integral is evaluated using the trapezoidal rule.
We can then examine how the residual varies with each of the state variables.
For example, if the residual of equation $i$ varies systematically with the state $a_j$, this may indicate that the current model is missing a function of $a_j$.

Providing all residuals to the LLM is expensive in terms of context and tokens.
Thus, rather than provide every residual to the LLM, we group the residuals into bins based on the values of the mean states.
We compute the mean residual within each bin, which gives a compact representation of how the unexplained dynamics vary across the observed state space.
The LLM receives summaries of these trends, along with the magnitude of the residuals for each equation.
For a given round of our discovery loop, the agents receive the leading fitted equations, validation scores, previous library proposals, and residual summaries.
The agents then propose new candidate libraries, which we fit using wSINDy-PL and evaluate using the selection criterion in Section~\ref{sec:selection}.

\paragraph{Conditional discovery.}
Our main approach combines polynomial wSINDy with LLM-guided library discovery through wSINDy-PL.
Since polynomial models can accurately represent many dynamical systems, we first fit polynomial libraries of maximum total degrees two, three, and five to our training trajectories. 
We then activate LLM discovery if any of the following conditions holds:
\begin{enumerate}
    \item The selected model has validation score $s>10^{-6}$.
    \item The selected model is polynomial and has a maximum total degree of at least five.
    \item The weak residuals exhibit significant systematic variations with the state variables, as determined by the residual diagnostic in Appendix~\ref{app:settings}.
\end{enumerate}

We note that these conditions are all heuristic, and do not guarantee that the selected model is symbolically incorrect.
The second condition is motivated by the fact that high-degree polynomial approximations are unusual in natural systems, and may represent truncated Taylor expansions of some nonpolynomial term.
The third condition allows us to detect missing dynamics that may not be apparent from the validation error alone.
If none of the conditions holds, we return the selected model without making any LLM calls.

Otherwise, we first perform a recognition step, where the LLM receives the recovered polynomial equations, their validation scores, and the observed state ranges.
The LLM then proposes possible closed-form expressions for the best polynomial models from the given equations.
If these proposals still have significant error, we enter our discovery loop.

The failure of wSINDy with polynomial libraries indicates the likely presence of nonpolynomial terms in our governing equations.
Thus, in discovery, we fit each proposed library to the original training observations using wSINDy-PL.
At each round of discovery, we select the best model and again evaluate our activation criteria.
The search continues until our acceptance criteria are satisfied or the search budget is exhausted.

{\color{purple}

}

\section{Numerical evaluation of LLM-wSINDy-PL}
\label{sec:experiments}
We now describe our LLM-guided numerical results on noise-free data.
As we will show, powerful LLMs are quite effective at generating different libraries for nonpolynomial systems.
When comparing all baselines in this section, we truncate all coefficients with absolute value less than $10^{-4}$ to zero before evaluating symbolic recovery, unless otherwise specified.
This is mostly relevant for our non-SINDy baselines, which do not inherently enforce sparsity and may recover many terms with small coefficients.

\subsection{Experimental setup for LLM-guided experiments}

All LLM runs are carried out with GPT-6-Luna using high reasoning, unless otherwise specified.
We provide all settings in Table \ref{tab:clean_experiment_settings} (Appendix \ref{app:settings}).
We also provide the reference and recovered governing equations for each method and independent run on ODEBench in the supplementary file \\
\texttt{odebench\_recovery\_equations.csv}, along with their symbolic recovery judgments.

\paragraph{Anonymized ODEBench.}
We use the same ODEBench trajectories as Section \ref{sec:parameterized_comparison}.
As in \citet{Abhyankar2026}, to reduce the chance of our agents recognizing equations from the benchmark name, we replace state names with generic labels (\texttt{a1}, \texttt{a2}, etc.).
We also withhold the system identity and governing expression from every LLM prompt.

\paragraph{LLM-wSINDy-PL configurations.}
We initialize LLM-wSINDy-PL, employing multiple agents within the discovery loop.
We cap our discovery loop at 5 rounds, where each agent may propose up to five libraries per round.
Our two-agent runs have one agent specified to refine the current leading hypothesis, and a second agent which always searches for an alternative hypothesis.
Our four-agent runs add one agent which attempts to simplify the leading hypothesis, and another which is told to always explicitly challenge the leading hypothesis.
The goal of assigning agents different roles is to encourage greater diversity of library proposals.

\paragraph{Baselines.}
Our numerical baselines are wSINDy with polynomial libraries, PySR \citep{Cranmer2023}, 
LLM-SR \citep{Shojaee2025}, and LLM-guided PySR.
Weak SINDy uses 2nd, 3rd, and 5th order polynomial libraries, with no shape parameters.
LLM-SR provides skeleton equations for the ODEs directly, and the coefficients are optimized using BFGS. 
LLM-guided PySR uses the released LLM-ACES code \citep{Abhyankar2026}, but without active data acquisition.
Active data acquisition is a critical component of LLM-ACES, so we refer to the fixed-data version as LLM-guided PySR to avoid confusion.
We note that although ODEFormer was introduced with ODEBench \citep{dAscoli2024}, it was made to reconstruct equations from single trajectories.
The authors of ODEFormer explicitly state in \citep{dAscoli2024} that the method performs worse with multi-trajectory inference, which we also observed in our testing and so we exclude ODEFormer results here.
All baselines other than wSINDy use the strong-form dynamics.
Following MDBench \cite{bideh2026_MD}, we approximate time derivatives of our trajectories using centered differences.

\paragraph{LLM Cost.}
We report LLM tokens and estimated relative dollar cost.
Let $c_{\mathrm{in}}$ be the assumed price of one million GPT-6-Luna input tokens.
We assume a price of $5c_{\mathrm{in}}$ for one million Luna output tokens.
GPT-6.1-Sol is 20$\times$ more expensive than Luna per input and output token.
At the time of writing, $c_{\mathrm{in}} = \$0.10$.

{\color{purple}

}

\begin{figure}[t]
    \centering
    \includegraphics[width=\linewidth]{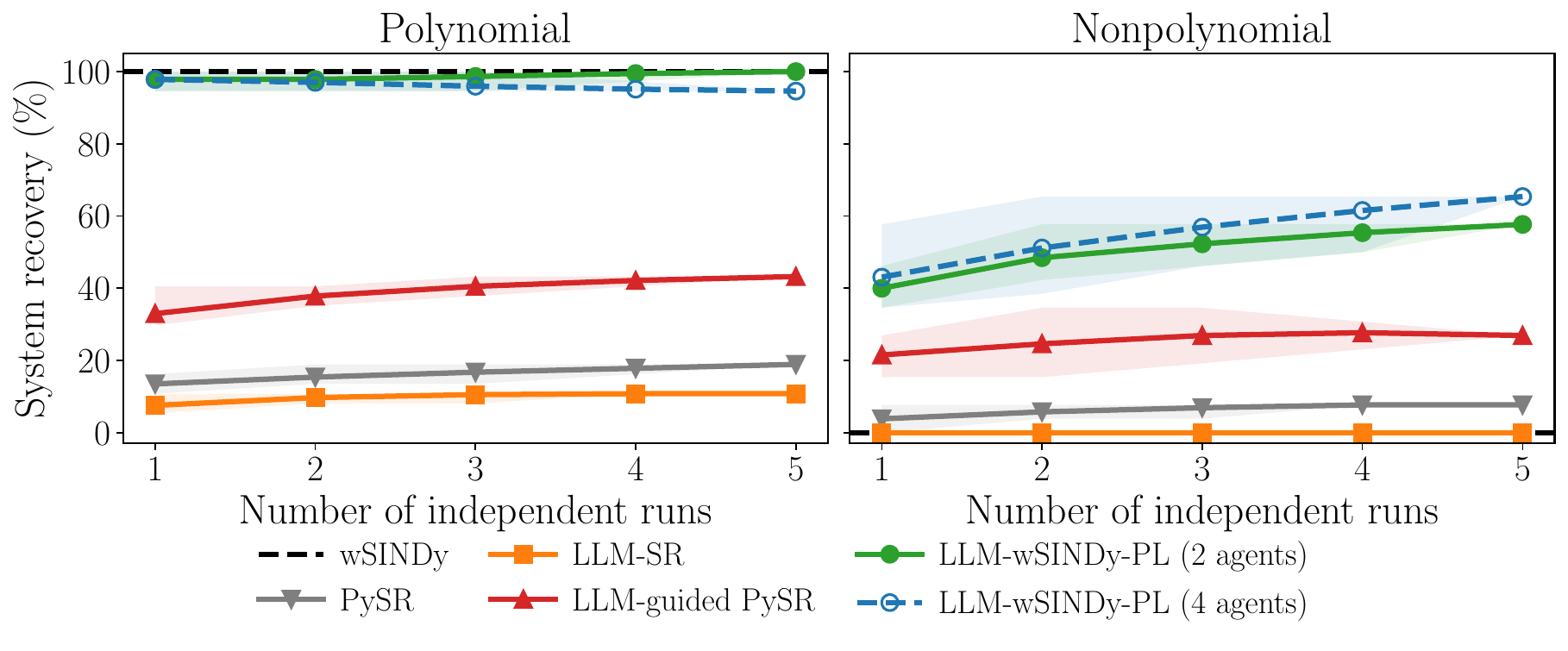}
   \caption{Validation-based system recovery over independent runs for polynomial (left) and nonpolynomial (right) systems on ODEBench.
    For each combination of $k$ independent runs, we select the model with the lowest validation error for each system and evaluate its symbolic recovery.
    The curves show the mean recovery over all combinations of the five independent runs, and the shaded regions show the minimum and maximum recovery.
    }
    \label{fig:val_acc}
\end{figure}

\subsection{Discovery on noise-free data}
\label{sec:clean_results}

Table~\ref{tab:clean_results} compares symbolic recovery, numerical accuracy, and estimated LLM cost on ODEBench.
As expected, wSINDy with polynomial libraries recovers all 37 polynomial systems but fails to recover any of the 26 nonpolynomial systems.
By introducing LLM-generated parameterized libraries, we recover substantially more equations while retaining nearly perfect recovery of polynomial systems.
With two agents, LLM-wSINDy-PL recovers an average of 77.6\% of the governing equations and 74.0\% of the complete systems.
This significantly outperforms the best LLM baseline, LLM-guided PySR, which recovers 36.4\% of equations and 28.3\% of the systems.
The recovery of nonpolynomial systems is particularly interesting, as the choice of candidate library functions is not straightforward.
LLM-wSINDy-PL recovers 40.0\% of these systems using two agents, compared to 21.5\% for LLM-guided PySR.

Despite achieving higher recovery rates, LLM-wSINDy-PL also requires substantially fewer LLM resources than the baselines.
Our two-agent configuration reduces the estimated LLM cost by 57.4\% relative to LLM-guided PySR.
This reduction in cost comes in part from leveraging polynomial wSINDy before introducing the LLM, but also from the numerical efficiency of wSINDy-PL.
Rather than relying on an LLM to repeatedly propose complete equations or guide an expensive symbolic search, we use the LLM to propose candidate libraries and leave the identification of active functions and their parameters to the numerical solver.

Increasing the number of agents from two to four only provides a modest improvement in nonpolynomial system recovery, from 40.0\% to 43.1\%.
Thus, the two-agent configuration provides a more favorable balance between symbolic recovery and LLM cost.
We note that both configurations occasionally fail to recover polynomial systems that were correctly identified by the initial wSINDy fit.
This occurs because our discovery activation and model selection criteria are based on numerical accuracy and complexity, which do not guarantee symbolic correctness.
For example, a high-degree polynomial model may trigger further discovery even when it represents the true governing equations.

\paragraph{Validation-based recovery over independent runs.}
Given that the LLM results are inherently stochastic, another approach is to combine results from the 5 independent runs.
Figure \ref{fig:val_acc} calculates the cumulative percentage of correct systems recovered over the baselines, based on validation error over each seed.
In other words, for each system we consider the equations which achieved the lowest validation error across 5 independent runs of each baseline.
We also consider true final equations chosen through an oracle in the Appendix \ref{app:clean_LLMwsindypl} (Figure \ref{fig:oracle_acc}).
Considering the 5 results as independent runs, recovery of LLM-wSINDy-PL with 2 and 4 agents increases from 40\% and 43.1\% to 57.7\% and 65.4\%, respectively.

\subsection{Effect of LLM capabilities on library discovery}
The accuracy of LLM-wSINDy-PL heavily depends on the ability of the LLM to propose suitable candidate functions.
To examine the effect of LLM capabilities on equation discovery, we consider GPT-6.1-Sol on the 26 nonpolynomial systems in ODEBench.

Table~\ref{tab:nonpoly_model_comparison} compares the performance of a single Sol agent with our two and four-agent Luna configurations.
Increasing the number of Luna agents from two to four improves nonpolynomial system recovery from $40.0\%$ to $43.1\%$.
In contrast, a single Sol agent recovers an average of $77.7\%$ of the nonpolynomial systems.
We also observe substantially less variation in recovery rates across independent runs with Sol.
Sol achieves these higher recovery rates using approximately one-sixth as many tokens as the four-agent Luna configuration, although its estimated LLM cost is over $3\times$ higher.
These results suggest that improving the quality of the proposed libraries may be more effective than increasing the number of agents or proposals involved in library discovery.

\begin{table*}[t]
\centering
\begin{threeparttable}
\caption{Clean-data discovery on ODEBench.
Estimated LLM cost is relative to one million Luna input tokens and accounts for model-specific input and output rates.
Accuracy for stochastic methods is reported as mean $\pm$ sample standard deviation over five independent runs.
\textbf{Bold} indicates the best value in each column and any mean within one standard deviation of that entry.}
\label{tab:clean_results}
\setlength{\tabcolsep}{1.5pt}
\begin{tabular}{@{}lllllll@{}}
\toprule
& \multicolumn{3}{c}{All systems}
& \multicolumn{2}{c}{System recovery} & \\
\cmidrule(lr){2-4}\cmidrule(lr){5-6}
Method
& \makecell{RHS $<1\%$ \\ (\%)}
& \makecell{Equations \\ (\%)}
& \makecell{Systems \\ (\%)}
& \makecell{Polynomial \\ (\%)}
& \makecell{Nonpoly. \\ (\%)}
& Cost \\
\midrule
Polynomial wSINDy
& $74.6$ & $69.2$ & $58.7$ & $\mathbf{100.0}$ & $0$ & $\mathbf{0}$ \\
PySR (no LLM)
& $39.0\pmn{6.7}$ & $16.4\pmn{2.4}$ & $9.8\pmn{1.3}$ & $13.5\pmn{1.9}$ & $4.6\pmn{1.7}$ & $\mathbf{0}$ \\
LLM-SR
& $38.7\pmn{3.7}$ & $10.1\pmn{2.2}$ & $4.4\pmn{1.3}$ & $7.6\pmn{2.3}$ & $0$ & $32.11\pmn{0.23}$ \\
LLM-guided PySR
& $67.0\pmn{3.1}$ & $36.4\pmn{2.7}$ & $28.3\pmn{1.7}$ & $33.0\pmn{4.4}$ & $21.5\pmn{4.4}$  & $24.55\pmn{1.73}$ \\
\midrule
LLM-wSINDy-PL (2 agents)
& $\mathbf{85.1}\pmn{2.1}$ & $\mathbf{77.6}\pmn{2.6}$ & $\mathbf{74.0}\pmn{2.1}$ & $97.8\pmn{2.3}$ & $\mathbf{40.0}\pmn{4.4}$ & $10.45\pmn{0.32}$ \\
LLM-wSINDy-PL (4 agents)
& $\mathbf{85.7}\pmn{1.1}$ & $\mathbf{77.9}\pmn{3.3}$ & $\mathbf{75.2}\pmn{3.1}$ & $97.8\pmn{3.0}$ & $\mathbf{43.1}\pmn{8.8}$ & $16.67\pmn{0.61}$ \\
\bottomrule
\end{tabular}
\end{threeparttable}
\end{table*}

\begin{table*}[t]
\centering
\begin{threeparttable}
\caption{LLM-wSINDy-PL on the 26 nonpolynomial ODEBench systems.
Accuracy is reported as mean $\pm$ sample standard deviation over five independent runs. 
\textbf{Bold} indicates the best value in each column and any mean within one standard deviation of that entry.}
\label{tab:nonpoly_model_comparison}
\setlength{\tabcolsep}{15pt}
\begin{tabular}{@{}lrrrrr@{}}
\toprule
Model & \makecell{RHS $<1\%$ \\ (\%)} & \makecell{Equations \\ (\%)} & \makecell{Systems \\ (\%)} & \makecell{Tokens \\ (M)} & Cost \\
\midrule
Luna (2 agents) & $63.8\pmn{5.2}$ & $42.8\pmn{4.8}$ & $40.0\pmn{4.4}$ & $4.28\pmn{0.11}$ & $\mathbf{8.85}\pmn{0.29}$ \\
Luna (4 agents) & $65.4\pmn{2.7}$ & $44.7\pmn{7.2}$ & $43.1\pmn{8.8}$ & $7.03\pmn{0.28}$ & $14.30\pmn{0.64}$ \\
Sol (1 agent) & $\mathbf{86.2}\pmn{2.1}$ & $\mathbf{77.7}\pmn{1.3}$ & $\mathbf{77.7}\pmn{1.7}$ & $\mathbf{1.16}\pmn{0.06}$ & $45.54\pmn{1.93}$ \\
\bottomrule
\end{tabular}
\end{threeparttable}
\end{table*}

\subsection{Ablations}

\paragraph{Varying truncation threshold.}

\begin{figure}[t]
    \centering
    \includegraphics[width=0.75\linewidth]{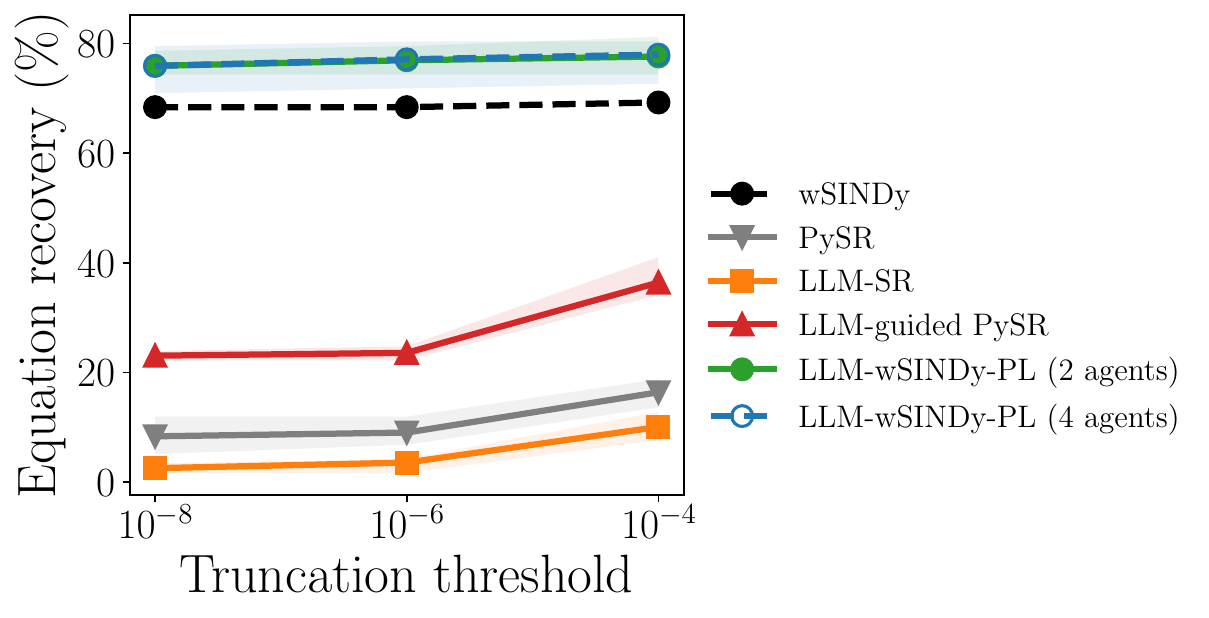}
    \caption{Recovery sensitivity to the truncation threshold when removing small coefficients.
    Shaded regions indicate the maximum and minimum percentages of equations recovered over all runs, and lines indicate the means.
    SINDy-based approaches are less sensitive to truncation threshold due to inherent sparsity promotion.
    }
    \label{fig:trunc_acc}
\end{figure}

The results reported in Table~\ref{tab:clean_results} are after truncating terms of the selected model with coefficients that have magnitudes below $10^{-4}$.
This choice is fairly arbitrary, and we note that the smallest coefficient in our ODEBench examples is on the order of $10^{-4}$, so a larger threshold would lose information from the true systems.
In Figure \ref{fig:trunc_acc}, we consider a small ablation over different truncation thresholds.
The accuracy of LLM-SR, PySR, and LLM-guided PySR drops significantly with lower thresholds, while wSINDy and wSINDy-PL are fairly resistant to the truncation threshold.
So, wSINDy's inherent sparsity promotion helps us to retain results that are robust to truncation thresholds, while our baselines are far more sensitive to this hyperparameter.

\paragraph{One-shot recognition and direct discovery.}
We provide two ablations of our LLM-wSINDy-PL discovery approach in Table \ref{tab:clean_results_app} (Appendix \ref{app:clean_LLMwsindypl}).
The first is one-shot recognition, where we rely only on the recognition stage of our discovery loop, and never enter discovery. 
Without the discovery loop, nonpolynomial system recovery drops from 40\% with two agents to only 15.4\%, showing that our discovery loop does help to improve nonpolynomial system recovery.
The second ablation is direct discovery, where we do not run our initial polynomial wSINDy step, and instead have the LLM generate the entire library. 
Direct discovery reduces the recovery rates of both polynomial and nonpolynomial systems at a higher token cost, helping to justify running the token-free wSINDy stage first.

\section{Discussion}
\label{sec:discussion}
We introduced wSINDy-PL, which combines parameterized libraries, weak-form regression, variable projection, and STLS for equation discovery.
By exploiting the linear dependence of the governing equations on their coefficients, wSINDy-PL reduces the dimension of the nonlinear optimization problem.
Our numerical experiments demonstrate that this approach is particularly effective when the candidate library contains the correct functional forms and relatively few irrelevant functions.
Motivated by these observations, we introduced LLM-wSINDy-PL, where LLMs construct targeted candidate libraries rather than complete governing equations.
This allows us to leverage the reasoning capabilities of LLMs while retaining the numerical efficiency and sparsity promotion of SINDy.

There remain several opportunities to improve our approach.
Our numerical results show that even small measurement noise can hinder recovery of nonpolynomial systems, and our theoretical analysis characterizes an additional source of parameter uncertainty that helps explain these difficulties.
It would be interesting to see if we could derive a more noise-resistant method in these nonpolynomial cases.
As for LLM-wSINDy-PL, our numerical criteria used to activate and terminate LLM discovery do not guarantee symbolic correctness, and they could be improved.
In particular, we may develop a better gate criterion to activate the agentic discovery loop for noisy data.
Finally, it would be interesting to extend these results to partial differential equations by leveraging existing work applying SINDy to PDEs.

\section*{Acknowledgements}
This work was performed under the auspices of the U.S. Department of Energy by Lawrence Livermore National Laboratory under Contract DE-AC52-07NA27344, and was supported by the Laboratory Directed Research and Development program at LLNL under project 27-SI-001. LLNL-JRNL-2027686

\bibliographystyle{plainnat}
\bibliography{references}

\clearpage
\appendix

\section{Additional mathematical details}
\subsection{Proof of Theorem~\ref{prop:shape_sensitivity}}
\label{app:identifiability_proofs}

\begin{proof}
We define the residual of the noise-free regression problem as
\begin{equation}
    \vc r(\vc c,\vc\theta) = \vc b^\star-M(\vc\theta)\vc c,
\end{equation}
and the residual of the perturbed regression problem as
\begin{equation}
    \widetilde{\vc r}(\vc c,\vc\theta) = \widetilde{\vc b}-\widetilde{M}(\vc\theta)\vc c.
\end{equation}

\medskip
\noindent\textit{(i) Existence and local uniqueness.}
Differentiating $\vc r$ with respect to the linear coefficients $\vc c$ and nonlinear parameters $\vc\theta$ gives
\begin{equation}
    \left.
    \begin{pmatrix}
    \dfrac{\partial\vc r}{\partial\vc c} &
    \dfrac{\partial\vc r}{\partial\vc\theta}
    \end{pmatrix}
    \right|_{(\vc c^\star,\vc\theta^\star)}
    =-\begin{pmatrix}M^\star&H^\star\end{pmatrix}
    =-J^\star.
    \label{eq:reference_jacobian}
\end{equation}
To show that $J^\star$ has full column rank, suppose that $M^\star\vc u+H^\star\vc v=0$.
Multiplying both sides by $I-P^\star$ gives $S^\star\vc v=0$, and thus $\vc v=0$ by the full column rank assumption on $S^\star$.
The full column rank assumption on $M^\star$ then gives $\vc u=0$.

For ease of notation, we collect the optimization variables into a vector $\vc x=(\vc c^\top,\vc\theta^\top)^\top$ and denote the reference solution by $\vc x^\star$.
We define
\begin{equation}
    F(\vc x;\delta\vc b,\delta M) = \nabla_{\vc x}\|\widetilde{\vc r}(\vc x)\|^2,
    \label{eq:stationary_map}
\end{equation}
such that the stationary points of the perturbed regression problem satisfy $F(\vc x;\delta\vc b,\delta M)=0$.
Since $\vc r(\vc x^\star)=0$, we have $F(\vc x^\star;0,0)=0$.
Furthermore, the Jacobian of $F$ with respect to $\vc x$ is the Hessian of the squared residual norm, which at the noise-free reference solution is given by
\begin{equation}
    D_{\vc x}F(\vc x^\star;0,0) = 2(J^\star)^\top J^\star.
\end{equation}
Since $J^\star$ has full column rank, this Hessian is invertible.

By the smoothness assumptions on $M$ and $\delta M$, the map $F$ is continuously differentiable.
Thus, by the implicit function theorem, for sufficiently small perturbations, there exists a unique stationary point $\hat{\vc x}$ in a neighborhood of $\vc x^\star$, which depends continuously differentiably on the perturbations $(\delta\vc b,\delta M)$.
By continuity, the Hessian at $\hat{\vc x}$ remains positive definite, and hence $\hat{\vc x}$ is a strict local minimizer.

Since $M^\star$ has full column rank, $\widetilde{M}(\vc\theta)$ retains full column rank in a neighborhood of $\vc\theta^\star$ for sufficiently small perturbations.
Thus, the linear least-squares solution is unique and varies continuously with $\vc\theta$.
Consequently, the local minimizer of the joint regression problem is also a local minimizer of the variable projection problem.

\medskip
\noindent\textit{(ii) Parameter sensitivity.}
From the differentiability of $\hat{\vc x}$ with respect to the perturbations established in part (i), we have
\begin{equation}
    \|\hat{\vc x}-\vc x^\star\|
    =\mathcal{O}(\delta).
    \label{eq:joint_perturbation_order}
\end{equation}
Defining $\Delta\vc c=\hat{\vc c}-\vc c^\star$ and $\Delta\vc\theta=\hat{\vc{\theta}}-\vc\theta^\star$, it follows from \eqref{eq:joint_perturbation_order} that $\Delta\vc c=\mathcal{O}(\delta)$ and $\Delta\vc\theta=\mathcal{O}(\delta)$.

A Taylor expansion of the perturbed residual about the reference solution yields
\begin{equation}
    \widetilde{\vc r}(\hat{\vc x}) = \delta\vc b-\delta M(\vc\theta^\star)\vc c^\star - M^\star\Delta\vc c-H^\star\Delta\vc\theta +\mathcal{O}(\delta^2)= \vc e-M^\star\Delta\vc c-H^\star\Delta\vc\theta +\mathcal{O}(\delta^2),
    \label{eq:residual_expansion}
\end{equation}
where $\vc e$ is defined in \eqref{eq:effective_perturbation}.
Similarly, the Jacobian of the perturbed residual satisfies
\begin{equation}
    \frac{\partial\widetilde{\vc r}}{\partial\vc x}(\hat{\vc x}) =-J^\star+\mathcal{O}(\delta).
    \label{eq:jacobian_expansion}
\end{equation}
Since $\hat{\vc x}$ is a stationary point of the perturbed regression problem, we have from \eqref{eq:stationary_map}
\begin{equation}
    \left(\frac{\partial\widetilde{\vc r}}
    {\partial\vc x}(\hat{\vc x})\right)^\top
    \widetilde{\vc r}(\hat{\vc x})=0.
    \label{eq:perturbed_stationarity}
\end{equation}
Substituting \eqref{eq:residual_expansion} and \eqref{eq:jacobian_expansion} into \eqref{eq:perturbed_stationarity}, and noting that
$\widetilde{\vc r}(\hat{\vc x})=\mathcal{O}(\delta)$ gives
\begin{equation}
    (J^\star)^\top(\vc e-M^\star\Delta\vc c -H^\star\Delta\vc\theta)=\mathcal{O}(\delta^2).
\end{equation}
Using the definition of $J^\star$ in \eqref{eq:reference_jacobian}, we obtain
\begin{align}
    (M^\star)^\top(\vc e-M^\star\Delta\vc c-H^\star\Delta\vc\theta) &= \mathcal{O}(\delta^2),
    \label{eq:linear_stationarity}\\
    (H^\star)^\top(\vc e-M^\star\Delta\vc c-H^\star\Delta\vc\theta) &= \mathcal{O}(\delta^2).
    \label{eq:nonlinear_stationarity}
\end{align}
Since $M^\star$ has full column rank, solving \eqref{eq:linear_stationarity} for $\Delta\vc c$ gives
\begin{equation}
    \Delta\vc c=(M^\star)^+(\vc e-H^\star\Delta\vc\theta) + \mathcal{O}(\delta^2).
    \label{eq:coefficient_perturbation}
\end{equation}
Substituting \eqref{eq:coefficient_perturbation} into \eqref{eq:nonlinear_stationarity} gives
\begin{equation}
    (H^\star)^\top(I-P^\star)(\vc e-H^\star\Delta\vc\theta) = \mathcal{O}(\delta^2).
\end{equation}
Since $I-P^\star$ is symmetric and idempotent, and
$S^\star=(I-P^\star)H^\star$, we have
\begin{equation}
    (S^\star)^\top S^\star\Delta\vc\theta = (S^\star)^\top(I-P^\star)\vc e+\mathcal{O}(\delta^2).
\end{equation}
Using the full column rank assumption on $S^\star$, we obtain
\begin{equation}
    \Delta\vc\theta=(S^\star)^+(I-P^\star)\vc e + \mathcal{O}(\delta^2).
    \label{eq:shape_perturbation}
\end{equation}

Since $(S^\star)^\top(I-P^\star)=(S^\star)^\top$, we have
$(S^\star)^+(I-P^\star)=(S^\star)^+$.
Thus, \eqref{eq:shape_perturbation} gives the first-order perturbation for the shape parameters \eqref{eq:theta_expansion}.
Substituting this expression into \eqref{eq:coefficient_perturbation} gives
\begin{equation}
    \Delta\vc c =
    (M^\star)^+\vc e
    -(M^\star)^+H^\star(S^\star)^+\vc e
    +\mathcal{O}(\delta^2),
\end{equation}
which establishes \eqref{eq:coefficient_expansion}.

Taking the norm of \eqref{eq:shape_perturbation} and using $\|(S^\star)^+\|_2=\sigma_{\min}(S^\star)^{-1}$ gives the bound on the nonlinear shape parameters \eqref{eq:shape_error_bound}.
Finally, taking the norm of \eqref{eq:coefficient_perturbation} and using
$\|(M^\star)^+\|_2=\sigma_{\min}(M^\star)^{-1}$ gives
\begin{equation}
    \|\Delta\vc c\|
    \leq\frac{\|\vc e\|+\|H^\star\|_2\|\Delta\vc\theta\|}
    {\sigma_{\min}(M^\star)}
    +\mathcal{O}(\delta^2).
\end{equation}
Substituting \eqref{eq:shape_error_bound} and using
$\|(I-P^\star)\vc e\|\leq\|\vc e\|$ gives the bound on the linear coefficients in \eqref{eq:coefficient_error_bound}.
\end{proof}

\subsection{Proof of Corollary \ref{cor:coefficient_uncertainty}}
\label{app:coefficient_uncertainty_proof}
\begin{proof}
Since $\Sigma_e$ is positive definite, $\Sigma_e^{-1/2}$ is invertible.
Thus, the full column rank of $(M^\star\ H^\star)$, established in the proof of Theorem~\ref{prop:shape_sensitivity}, implies that $(\bar M^\star\ \bar H^\star)$ also has full column rank.
Consequently, both $\bar M^\star$ and $\bar S^\star$ have full column rank.
Applying \eqref{eq:coefficient_expansion} to the covariance-weighted regression problem gives
\begin{equation}
    \Delta\vc c =
    \left((\bar M^\star)^+-D^\star(\bar S^\star)^+\right)\bar{\vc e}
    +\mathcal{O}(\delta^2).
\end{equation}
Since $\bar{\vc e}$ has unit covariance, neglecting higher-order terms in the perturbation gives
\begin{equation}
    \Sigma_c\approx
    \left((\bar M^\star)^+-D^\star(\bar S^\star)^+\right)
    \left((\bar M^\star)^+-D^\star(\bar S^\star)^+\right)^\top.
\end{equation}
By construction, the columns of $\bar S^\star$ are orthogonal to those of $\bar M^\star$.
Consequently,
\begin{equation}
    (\bar M^\star)^+((\bar S^\star)^+)^\top=0,
\end{equation}
and the cross terms vanish.
Using the full column rank of $\bar M^\star$ and $\bar S^\star$, we obtain
\begin{equation}
    \Sigma_c\approx
    ((\bar M^\star)^\top\bar M^\star)^{-1}
    +D^\star((\bar S^\star)^\top\bar S^\star)^{-1}(D^\star)^\top,
\end{equation}
which establishes \eqref{eq:coefficient_covariance}.
\end{proof}
\subsection{Weighted weak-form regression}
\label{app:weighted_regression}

We describe the weighted regression formulations used in Section~\ref{sec:noisy_oracle}.
Let
\begin{equation}
    \vc r(\Xi,\vc\theta) = \operatorname{vec}
    \left(
        B-\proj(\vc\theta)\Xi
    \right),
\end{equation}
where $\operatorname{vec}$ stacks the columns of a matrix.
We consider the weighted regression problem
\begin{equation}
    \min_{\Xi\in\R^{J\times d},\ \vc\theta\in\Theta}
    \vc r(\Xi,\vc\theta)^\top
    \Sigma_r^{-1}
    \vc r(\Xi,\vc\theta),
    \label{eq:weighted_regression}
\end{equation}
where $\Sigma_r$ is an approximation of the covariance of the weak residuals.

\paragraph{Ordinary least squares.}
For OLS, we set $\Sigma_r=I$.
Then~\eqref{eq:weighted_regression} reduces to the unweighted regression problem in \eqref{eq:joint_opt}.

\paragraph{Generalized least squares.}
Following \citet{Messenger2021}, we first consider the effect of measurement noise on the weak targets.
For a single trajectory, the contribution of measurement noise to the weak target for state $i$ is
\begin{equation}
    \delta\vc b_i=-\dot{\Psi}\vc\epsilon_i,
\end{equation}
where $\vc\epsilon_i$ contains the measurement noise at the observation times.
For independent measurements with variance $\sigma_i^2$, the corresponding covariance is
\begin{equation}
    \Sigma_{b_i}
    =
    \sigma_i^2\dot{\Psi}\dot{\Psi}^\top.
    \label{eq:gls_covariance}
\end{equation}
We construct the full covariance matrix by combining the covariance matrices for all states and trajectories.
This formulation accounts for correlations between weak targets that arise from overlapping test functions, but neglects measurement noise in the evaluated library functions.

\paragraph{Iteratively reweighted least squares.}
To also account for measurement noise in the evaluated library functions, we use a first-order residual covariance approximation based on WENDy \cite{Bortz2023}.
For a fitted vector field $\hat{\vc f}$, the first-order change in the weak residual for state $i$ is
\begin{equation}
    \delta\vc r_i
    \approx
    -\dot{\Psi}\vc\epsilon_i
    -
    \Psi\sum_{j=1}^{d}
    D_{ij}\vc\epsilon_j,
\end{equation}
where
\begin{equation}
    D_{ij}
    =
    \operatorname{diag}
    \left(
        \frac{\partial\hat f_i}{\partial a_j}
        (\vc y(t_n))
    \right)_{n=0}^{N_t}.
\end{equation}
We define the block matrix $L$ with blocks
\begin{equation}
    L_{ij}
    =
    -\delta_{ij}\dot{\Psi}
    -
    \Psi D_{ij},
\end{equation}
where $\delta_{ij}$ is the Kronecker delta.
The resulting residual covariance approximation is
\begin{equation}
    \Sigma_r=L\Sigma_{\epsilon}L^\top,
    \label{eq:irls_covariance}
\end{equation}
where $\Sigma_{\epsilon}$ is the covariance of the measurement noise.

Unlike the GLS covariance in \eqref{eq:gls_covariance}, this covariance depends on the fitted vector field and includes correlations between the residuals of different equations.
We therefore solve \eqref{eq:weighted_regression} with a fixed covariance matrix and update the covariance using the fitted model.
We repeat this procedure for at most five iterations, with a relative coefficient convergence tolerance of $10^{-3}$.

For both GLS and IRLS, we estimate the measurement noise variance for each state $i$ from the training observations using sixth-order finite differences,
\begin{equation*}
    \widehat{\sigma}_i^2
    =
    \frac{1}{N_{\Delta}\binom{12}{6}}
    \sum_{\ell,m}
    \left(\Delta^6 y_i^{(\ell)}(t_m)\right)^2,
\end{equation*}
where $N_{\Delta}$ is the total number of differences across the training trajectories.
For sufficiently resolved dynamics, the high-order differences suppress the contribution of the underlying smooth trajectories.
We stabilize the covariance matrices before computing their Cholesky factorizations using a relative numerical floor of $10^{-8}$.
With the covariance fixed, we apply variable projection and STLS to the whitened regression problem.

The covariance approximation in \eqref{eq:irls_covariance} neglects higher-order effects of measurement noise.
Furthermore, unlike the original WENDy method, we must identify both the active library functions and their unknown nonlinear shape parameters.

\section{Experimental details}

\subsection{Numerical and experimental settings}
\label{app:settings}

\begin{table}[t]
\centering
\small
\caption{Experimental settings for equation discovery on ODEBench.
We evaluate each stochastic configuration over five independent runs.}
\label{tab:clean_experiment_settings}

\begin{tabularx}{\linewidth}{@{}p{0.22\linewidth}X@{}}
\toprule
Component & Experimental settings \\
\midrule

ODEBench &
We generate eight trajectories per system using LSODA, with an initial-condition perturbation scale of $0.1$ and random seed 42.
Each trajectory contains 501 equally spaced observations on $t\in[0,10]$.
We use four trajectories for training, two for validation, and two for testing. \\

\addlinespace
LLM-wSINDy-PL &
We initialize discovery using polynomial libraries of maximum total degrees 2, 3, and 5.
When activated, the recognition stage generates up to five candidate libraries using a single LLM request.
We allow up to five discovery rounds, with each agent proposing up to five libraries per round. \\

\addlinespace
LLM configurations &
We use \texttt{gpt-6-luna} with two or four agents on all 63 systems and \texttt{gpt-6.1-sol} with one agent on the 26 nonpolynomial systems.
Both models use high reasoning effort through Codex. \\

\addlinespace
PySR &
We use PySR version \texttt{1.5.10}, with 80 iterations, 15 populations, and a time limit of 120 seconds per search. \\

\addlinespace
LLM-guided PySR &
We use the LLM-ACES implementation with gpt-6-luna, without active data acquisition.
We allow ten discovery rounds with three concepts per round.
Each PySR search uses 20 iterations, 15 populations, and a time limit of 120 seconds. \\

\addlinespace
LLM-SR &
We use the released implementation with gpt-6-luna.
We allow up to 40 program evaluations per system, with four samples per LLM prompt. \\

\addlinespace
Symbolic recovery &
We use a coefficient truncation threshold of $10^{-4}$, a relative parameter tolerance of $0.05$, and an absolute tolerance of $10^{-9}$.
We evaluate nonpolynomial equations that cannot be resolved deterministically using gpt-6-luna with high reasoning effort. \\

\bottomrule
\end{tabularx}
\end{table}

{
\paragraph{Data and weak formulation.}
For each ODEBench system, we use four training trajectories, two validation trajectories, and two held-out test trajectories, each containing 501 equally spaced observations on $t\in[0,10]$.
Unless otherwise specified, we use weak test functions of polynomial order 8 with supports spanning 30 snapshots, $80\%$ overlap, and trapezoidal quadrature.
The validation windows have a horizon and reset stride of two time units.

\paragraph{Numerical solver.}
We use ordinary least squares without ridge regularization and sparsity thresholds $\tau\in\{0,10^{-3},10^{-2},5\times10^{-2}\}$.
We scale the library columns and weak targets using the RMS scales of the full vector regression problem.
For variable projection, we use bounded trust-region least squares with at most 80 function evaluations per starting point.
The starting points include the proposed initial parameter values and points at $25\%$ and $75\%$ of the parameter bounds, with additional seeded starting points for larger parameter sets.
We reject library functions that are not finite over the training and validation observations or whose denominators vanish or change sign between adjacent observations.

\paragraph{Residual diagnostics.}
Using nonoverlapping test-function supports, we group the weak residuals of each equation into six quantile bins for each state variable, based on the weighted mean states in \eqref{eq:mean_state}.
We identify significant residual variations when the magnitude of a bin mean exceeds both three standard errors and a numerical error floor.
The latter is the maximum of the estimated quadrature error, obtained using a coarser temporal grid, and $10^{-5}$ times the RMS weak-form rate of the corresponding equation.
For significant residuals, we provide the agents with finer binned summaries, correlations between residuals, and summaries of their joint dependence on state variables.

\paragraph{LLM discovery.}
Each library proposal contains at most 12 functions and at most two new nonlinear parameters, with up to four when justified.
We allow at most four nonlinear parameters per fitted model.
The agents do not receive benchmark names, reference equations, polynomial/nonpolynomial classifications, or test observations.

\paragraph{Supplementary data.}
We provide the reference and recovered governing equations for each method and independent run on ODEBench in the supplementary file \\
\texttt{odebench\_recovery\_equations.csv}, along with their symbolic recovery judgments.
}

\subsection{Parameterized sparse regression benchmarks}
\label{app:parameterized_benchmarks}

We provide the reference equations and numerical settings for the ADAM-SINDy benchmark and experiment in Section~\ref{sec:parameterized_comparison}.
The reference equations are used to construct the candidate libraries and evaluate symbolic recovery.

\subsubsection{ADAM-SINDy benchmark}

We consider the four autonomous ODE systems from \citet{viknesh2026}.
We use the reference equations and parameter values in their released implementation.

\paragraph{Periodically damped oscillator.}
\begin{equation}
\begin{aligned}
\dot a_1 &= a_2,\\
\dot a_2 &= -a_1+0.1a_2\cos(0.75a_1).
\end{aligned}
\end{equation}

\paragraph{Arnold--Beltrami--Childress (ABC) flow.}
\begin{equation}
\begin{aligned}
\dot a_1 &=
2\sin\left(\frac{\pi}{4}a_3\right)
+\cos\left(\frac{\pi}{3}a_2\right),\\
\dot a_2 &=
3\sin\left(\frac{\pi}{2}a_1\right)
+2\cos\left(\frac{\pi}{5}a_3\right),\\
\dot a_3 &=
\sin\left(\frac{\pi}{4.5}a_2\right)
+3\cos\left(\frac{\pi}{2.8}a_1\right).
\end{aligned}
\end{equation}

\paragraph{Modified Van der Pol oscillator.}
\begin{equation}
\begin{aligned}
\dot a_1 &= a_2,\\
\dot a_2 &=
-a_1+0.01a_2
\left(1-\operatorname{sign}(a_1)|a_1|^{2.15}\right).
\end{aligned}
\end{equation}

\paragraph{Chemical kinetics.}
\begin{equation}
\begin{aligned}
\dot a_1 &= 0.1-0.07a_1\exp(1.015a_2),\\
\dot a_2 &= -a_2+a_1\exp(1.025a_2).
\end{aligned}
\end{equation}

\subsubsection{ADAM-SINDy optimization settings}

For the original ADAM-SINDy benchmark, we use the optimization settings from the released implementation.
These settings are given in Table~\ref{tab:adam_settings}.
We repeat each experiment with five initializations of the adaptive sparsity weights.
The first initialization uses the random seed from the released implementation, and the remaining initializations use seeds 43 through 46.
The initial linear coefficients, nonlinear shape parameters, and training observations remain unchanged.

\begin{table}[t]
\centering
\caption{ADAM-SINDy optimization settings for its original benchmark.
All remaining settings follow the released implementation.}
\label{tab:adam_settings}
\begin{tabular}{@{}lrrr@{}}
\toprule
System & Iterations & Learning rate & Original seed \\
\midrule
Damped oscillator & 50,000 & 0.1 & 42 \\
ABC flow & 60,000 & 0.1 & 42 \\
Van der Pol & 32,000 & 0.01 & 34 \\
Chemical kinetics & 40,000 & 0.01 & 42 \\
\bottomrule
\end{tabular}
\end{table}

For ODEBench, we use the optimization settings of the chemical kinetics experiment for all 26 systems.
We repeat each experiment using random seeds 42 through 46.

\subsection{Symbolic recovery evaluator}
\label{app:evaluator}

We provide the prompt used to evaluate symbolic recovery
of nonpolynomial equations below.

\begin{promptbox}{Symbolic recovery evaluation prompt}
{\footnotesize
You are an independent evaluator of SYMBOLIC RECOVERY
of an autonomous ODE.
Evaluate exactly ONE state equation.
There are no method identities and no trajectory data.

\medskip
REFERENCE: \{reference\}\\
DISCOVERED: \{estimated\}\\
STATE VARIABLES: \{states\}\\
COEFFICIENT TOLERANCES: relative \{rtol\}; absolute \{atol\}.

\medskip

Give two separate judgments:

(A) structure: Are these the SAME MATHEMATICAL FUNCTIONAL FORM after treating
identifiable numerical constants as adjustable parameters? Accept exact algebraic,
trigonometric, rational, exponential, logistic/tanh, and reparameterization
identities. Do NOT accept polynomial/Taylor or other approximations to a
nonpolynomial function. Do NOT accept missing or extra nonzero functional terms.
Do not introduce new free parameters absent from the discovered equation to
make the forms match: sin(x) and cos(x) without an explicit phase shift are
NOT the same equation.
Don't equate an arbitrary rational form with another different rational form.

(B) coefficients: If A=yes, do all identifiable parameters agree within
abs(a-b) $<=$ \{atol\} + \{rtol\}*abs(a) after equivalent reparameterizations?
When parameters are absorbed into others, explicitly convert to a common
parameterization. Treat mathematical numeric constants (such as pi or power
exponents) appropriately; an exponent changing the functional family must fail
STRUCTURE regardless of coefficient proximity. Do not judge based on fitting
error over trajectories. If coefficient alignment is ambiguous/non-identifiable,
return uncertain rather than guessing.

For every meaningful comparable parameter provide a pair with a label, reference
value, and estimated value in coefficient\_pairs. Include effective coefficients
created by algebraic reparameterizations (e.g. tanh versus logistic). For equations
with implicit unit coefficients, include their values when appropriate.
Do not invent coefficients. Do not copy the reference values into the estimated
values. The program will independently check every provided pair.
Return JSON conforming to the required output schema. State a concrete identity
or reason, not merely that curves are similar. If not confident, return uncertain.

}
\end{promptbox}

\section{Additional numerical results}
\label{app:breakdown}

\begin{figure}[t]
    \centering
    \includegraphics[width=0.9\linewidth]{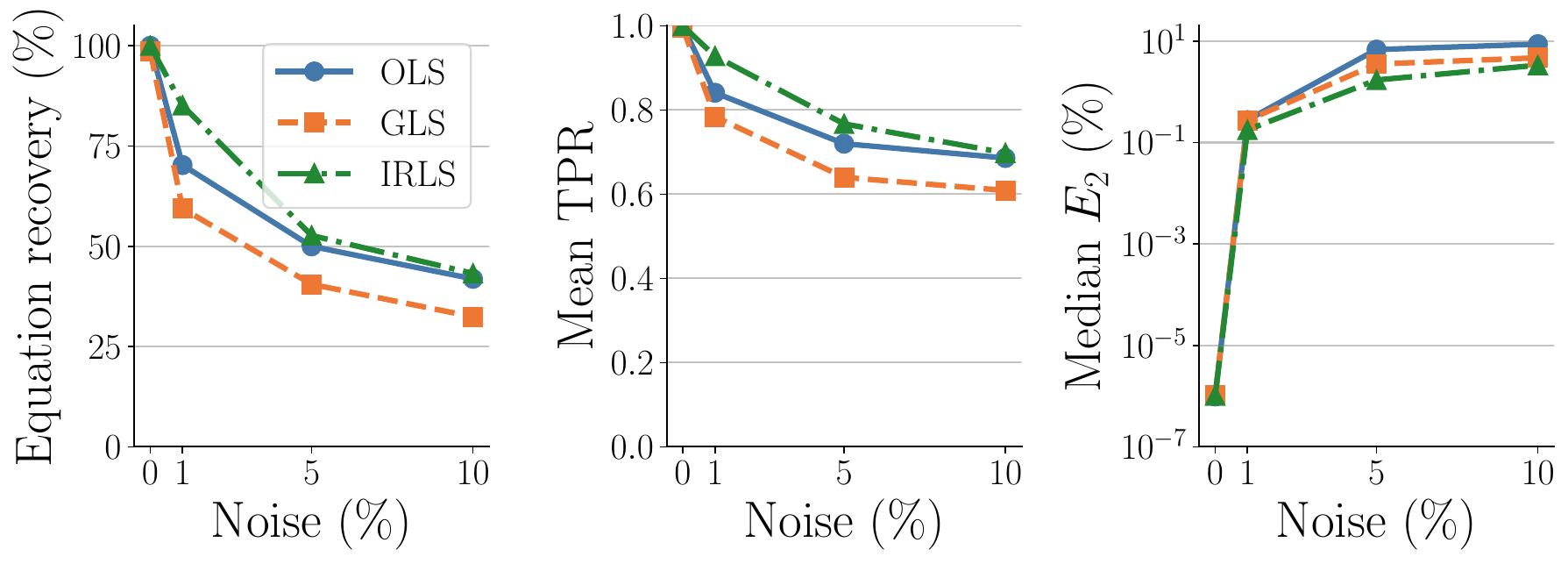}\\
    \caption{Recovery from noisy observations applying wSINDy-PL with oracle libraries to the 37 polynomial systems in ODEBench, using different least-squares approaches.
    All methods use the same candidate libraries, sparsity thresholds, and validation-based model selection.
    }
    \label{fig:noisy_oracle_poly}
\end{figure}

\begin{figure}[t]
    \centering
    \includegraphics[width=0.9\linewidth]{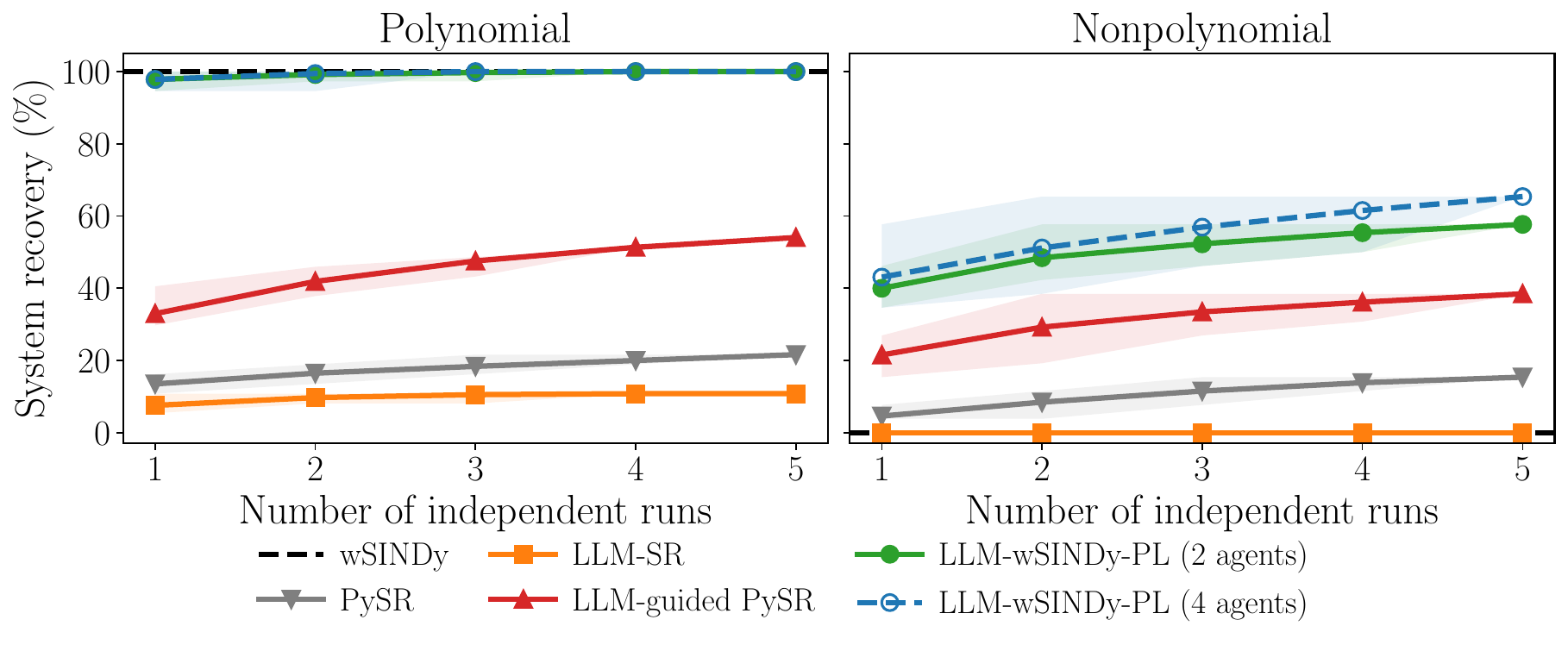}
    \caption{Oracle system recovery over independent runs for polynomial (left) and nonpolynomial (right) systems on ODEBench.
    For oracle recovery, a system is recovered if at least one of the $k$ independent runs recovers all its governing equations.
    The curves show the mean recovery over all combinations of the five independent runs, and the shaded regions show the minimum and maximum recovery.
    Symbolic recovery is evaluated with a truncation threshold of $10^{-4}$.}
    \label{fig:oracle_acc}
\end{figure}

\subsection{wSINDy-PL on noisy polynomial systems}
As discussed in Section~\ref{sec:noisy_oracle}, wSINDy-PL is sensitive to measurement noise when the candidate library contains nonpolynomial functions.
However, for polynomial systems, our method reduces to wSINDy. 
Thus, as a sanity check, we evaluate wSINDy-PL on the polynomial systems in ODEBench with additive Gaussian noise.
\paragraph{Noisy-data evaluation metrics.}
Symbolic recovery is a strict measure of equation discovery, particularly in the presence of measurement noise.
For polynomial systems, we therefore also consider the relative coefficient error and true positivity ratio (TPR) used in \cite{Messenger2021}.

Let $\Xi$ denote the true coefficient matrix.
We compute the relative coefficient error of our recovered coefficients $\hat{\Xi}$
\begin{equation}
    E_2=
    \|\hat{\Xi}-\Xi\|
    \|\Xi\|^{-1}.
    \label{eq:coefficient_error}
\end{equation}
We also measure the recovered support of polynomial systems through TPR,
\begin{equation}
    \mathrm{TPR}=
    \frac{TP}{TP+FP+FN},
    \label{eq:tpr}
\end{equation}
where $TP$, $FP$, and $FN$ denote the numbers of correctly identified, incorrectly included, and missing nonzero coefficients, respectively (true positive, false positive, and false negative).
A model has the correct support if $\mathrm{TPR}=1$.
For the examples here, we evaluate the support after removing recovered coefficients with magnitudes below $10^{-4}$.

Figure~\ref{fig:noisy_oracle_poly} shows the symbolic recovery, mean TPR, and median relative coefficient error of wSINDy-PL with oracle libraries on the 37 polynomial systems in ODEBench.
As expected, the symbolic recovery and TPR gradually decrease with increasing noise, rather than the large jump in error we saw from introducing noise in the nonpolynomial systems.

\subsection{LLM-wSINDy-PL ablations}
\label{app:clean_LLMwsindypl}
Table~\ref{tab:clean_results_app} reports equation recovery for the one-shot and direct discovery methods described in the main text.
Additionally, we test LLM-wSINDy-PL using two agents without specific prompts, which results in slightly lower accuracy and slightly higher tokens than our specialized agents.

Figure \ref{fig:oracle_acc} shows the oracle system accuracy of the best model for each LLM-based approach over 5 independent runs.
LLM-wSINDy-PL significantly outperforms the baselines in both polynomial and nonpolynomial accuracy.

\begin{table*}[t!]
\centering
\begin{threeparttable}
\caption{Clean-data discovery on ODEBench.
Symbolic recovery uses a truncation threshold of $10^{-4}$.
Estimated LLM cost is relative to one million Luna input tokens and accounts for model-specific input and output rates.
Accuracy for stochastic methods is reported as mean $\pm$ sample standard deviation over five independent runs.
\textbf{Bold} indicates the best value in each column and any mean within one standard deviation of that entry.}
\label{tab:clean_results_app}
\setlength{\tabcolsep}{1pt}
\begin{tabular}{@{}lrrrrrr@{}}
\toprule
& \multicolumn{3}{c}{All systems}
& \multicolumn{2}{c}{System recovery} & \\
\cmidrule(lr){2-4}\cmidrule(lr){5-6}
Method
& \makecell{RHS $<1\%$ \\ (\%)}
& \makecell{Equations \\ (\%)}
& \makecell{Systems \\ (\%)}
& \makecell{Polynomial \\ (\%)}
& \makecell{Nonpoly. \\ (\%)}
& Cost \\
\midrule
Polynomial wSINDy
& $74.6$ & $69.2$ & $58.7$ & $\mathbf{100.0}$ & $0$ & $\mathbf{0}$ \\
PySR (no LLM)
& $39.0\pmn{6.7}$ & $16.4\pmn{2.4}$ & $9.8\pmn{1.3}$ & $13.5\pmn{1.9}$ & $4.6\pmn{1.7}$ & $\mathbf{0}$  \\
LLM-SR
& $38.7\pmn{3.7}$ & $10.1\pmn{2.2}$ & $4.4\pmn{1.3}$ & $7.6\pmn{2.3}$ & $0$ & $32.11\pmn{0.23}$ \\
LLM-guided PySR
& $67.0\pmn{3.1}$ & $36.4\pmn{2.7}$ & $28.3\pmn{1.7}$ & $33.0\pmn{4.4}$ & $21.5\pmn{4.4}$ & $24.55\pmn{1.73}$ \\
\midrule
One-shot
& $78.4\pmn{0.9}$ & $72.6\pmn{0.6}$ & $65.1\pmn{1.1}$ & $\mathbf{100.0}$ & $15.4\pmn{2.7}$ &  $1.23\pmn{0.05}$ \\
Direct (2 agents)
& $76.2\pmn{1.6}$ & $65.5\pmn{2.1}$ & $59.0\pmn{3.1}$ & $82.2\pmn{4.9}$ & $26.2\pmn{5.0}$ & $12.75\pmn{1.07}$ \\
Direct (4 agents)
& $80.3\pmn{2.7}$ & $69.9\pmn{4.1}$ & $65.4\pmn{6.4}$ & $85.9\pmn{3.5}$ & $\mathbf{36.2}\pmn{11.1}$ &  $25.66\pmn{1.00}$ \\
Conditional (2 general agents) & $\mathbf{86.3}\pmn{2.1}$ & $\mathbf{76.9}\pmn{3.1}$ & $\mathbf{72.7}\pmn{4.1}$ & $97.8\pmn{2.3}$ & $\mathbf{36.9}\pmn{8.0}$ &  $11.01\pmn{0.44}$ \\
Conditional (2 agents)
& $\mathbf{85.1}\pmn{2.1}$ & $\mathbf{77.6}\pmn{2.6}$ & $\mathbf{74.0}\pmn{2.1}$ & $97.8\pmn{2.3}$ & $\mathbf{40.0}\pmn{4.4}$ &  $10.45\pmn{0.32}$ \\
Conditional (4 agents)
& $\mathbf{85.7}\pmn{1.1}$ & $\mathbf{77.9}\pmn{3.3}$ & $\mathbf{75.2}\pmn{3.1}$ & $97.8\pmn{3.0}$ & $\mathbf{43.1}\pmn{8.8}$ &  $16.67\pmn{0.61}$ \\
\bottomrule
\end{tabular}
\end{threeparttable}
\end{table*}

\section{ODEBench reference equations}
\label{app:odebench_equations}

For completeness, we list the reference equations for all 63 ODEBench systems \cite{dAscoli2024} in Table~\ref{tab:odebench_equations}.
The case indices correspond to the anonymized systems used throughout this manuscript.
The benchmark contains 37 polynomial systems (74 scalar equations) and 26 nonpolynomial systems (43 scalar equations).
The reference equations are withheld from the LLMs during equation discovery.

\begingroup
\small
\setlength{\tabcolsep}{5pt}
\renewcommand{\arraystretch}{1.2}
\begin{longtable}{@{}lll@{}}
\caption{Reference equations for the anonymized ODEBench systems.
P and NP denote polynomial and nonpolynomial systems, respectively.}
\label{tab:odebench_equations}\\
\toprule
Case & Class & Governing equations \\
\midrule
\endfirsthead
\multicolumn{3}{@{}l}{\textit{Table \thetable\ continued.}} \\
\toprule
Case & Class & Governing equations \\
\midrule
\endhead
\midrule
\multicolumn{3}{r@{}}{\textit{Continued on the next page.}} \\
\endfoot
\bottomrule
\endlastfoot
001 & P & $\begin{aligned}[t]
\dot a_1 &= 0.65 a_{1} a_{2} \\
\dot a_2 &= - a_{1}^{2} + a_{2}^{2}
\end{aligned}$ \\[3pt]
002 & P & $\begin{aligned}[t]
\dot a_1 &= - 1.12333333333333 a_{1}^{3} + 3.37 a_{1} + 3.37 a_{2} \\
\dot a_2 &= - 0.29673590504451 a_{1}
\end{aligned}$ \\[3pt]
003 & NP & $\begin{aligned}[t]
\dot a_1 &= a_{1} \left(1 - a_{1}\right) - \frac{0.08 a_{1}}{a_{1} + 0.8}
\end{aligned}$ \\[3pt]
004 & P & $\begin{aligned}[t]
\dot a_1 &= a_{2} \\
\dot a_2 &= - 4.5 a_{1} - 0.43 a_{2}
\end{aligned}$ \\[3pt]
005 & P & $\begin{aligned}[t]
\dot a_1 &= 0.14 a_{1} \left(1 - 0.00769230769230769 a_{1}\right) \\
&\quad \times \left(0.227272727272727 a_{1} - 1\right)
\end{aligned}$ \\[3pt]
006 & NP & $\begin{aligned}[t]
\dot a_1 &= 0.4 a_{1} \left(1 - 0.01 a_{1}\right) - \frac{0.24 a_{1}}{a_{1} + 50}
\end{aligned}$ \\[3pt]
007 & NP & $\begin{aligned}[t]
\dot a_1 &= a_{2} \\
\dot a_2 &= - 0.9 \sin{\left(a_{1} \right)}
\end{aligned}$ \\[3pt]
008 & NP & $\begin{aligned}[t]
\dot a_1 &= - \frac{0.4 a_{1} a_{2}}{a_{1} + 0.1} - 0.05 a_{1} + 0.1 \\
\dot a_2 &= - \frac{7.95 a_{1} a_{2}}{a_{2} + 2} - \frac{0.2 a_{2}}{a_{2} + 0.1} + 0.6 a_{3} \left(a_{2} + 0.1\right) \\
\dot a_3 &= \frac{7.95 a_{1} a_{2}}{a_{2} + 2} + \frac{0.2 a_{2}}{a_{2} + 0.1} - 0.6 a_{3} \left(a_{2} + 0.1\right)
\end{aligned}$ \\[3pt]
009 & P & $\begin{aligned}[t]
\dot a_1 &= - 0.28 a_{1} a_{3} \\
\dot a_2 &= 0.28 a_{1} a_{3} - 0.47 a_{2} \\
\dot a_3 &= 0.47 a_{2} - 0.3 a_{3} \\
\dot a_4 &= 0.3 a_{3}
\end{aligned}$ \\[3pt]
010 & P & $\begin{aligned}[t]
\dot a_1 &= - a_{1} + \left(- 15.3 a_{1} + 15.3 a_{2}\right) \left(a_{1}^{2} + 0.001\right) \\
\dot a_2 &= 0.3 - a_{1}
\end{aligned}$ \\[3pt]
011 & P & $\begin{aligned}[t]
\dot a_1 &= - 0.1 a_{1} + 0.1 a_{2} \\
\dot a_2 &= 0.21 a_{1} a_{3} - 0.21 a_{2} \\
\dot a_3 &= - 1.054 a_{1} a_{2} - 0.34 a_{3} + 1.394
\end{aligned}$ \\[3pt]
012 & P & $\begin{aligned}[t]
\dot a_1 &= - 0.5 a_{1}^{2} + 2.1 a_{1}
\end{aligned}$ \\[3pt]
013 & P & $\begin{aligned}[t]
\dot a_1 &= 5 a_{1} - a_{2} a_{3} \\
\dot a_2 &= a_{1} a_{3} - 10 a_{2} \\
\dot a_3 &= 0.333333333333333 a_{1} a_{2} - 3.8 a_{3}
\end{aligned}$ \\[3pt]
014 & P & $\begin{aligned}[t]
\dot a_1 &= a_{1} \left(- a_{1} - 2 a_{2} + 3\right) \\
\dot a_2 &= a_{2} \left(- a_{1} - a_{2} + 2\right)
\end{aligned}$ \\[3pt]
015 & P & $\begin{aligned}[t]
\dot a_1 &= a_{1} \left(- 1.61 a_{1} a_{2} + a_{2}\right) \\
\dot a_2 &= a_{2} \left(- 1.61 a_{1} a_{2} + a_{1}\right)
\end{aligned}$ \\[3pt]
016 & NP & $\begin{aligned}[t]
\dot a_1 &= \frac{0.4 a_{1}^{5}}{a_{1}^{5} + 123} - 0.89 a_{1} + 1.4
\end{aligned}$ \\[3pt]
017 & NP & $\begin{aligned}[t]
\dot a_1 &= - 0.08 a_{1}^{2} - \sin{\left(a_{2} \right)} \\
\dot a_2 &= a_{1} - \frac{\cos{\left(a_{2} \right)}}{a_{1}}
\end{aligned}$ \\[3pt]
018 & NP & $\begin{aligned}[t]
\dot a_1 &= - 0.2 a_{1} + 1.2 - e^{- a_{1}}
\end{aligned}$ \\[3pt]
019 & P & $\begin{aligned}[t]
\dot a_1 &= - 10 a_{1} + 10 a_{2} \\
\dot a_2 &= - a_{1} a_{3} + 28 a_{1} - a_{2} \\
\dot a_3 &= a_{1} a_{2} - 2.66666666666667 a_{3}
\end{aligned}$ \\[3pt]
020 & NP & $\begin{aligned}[t]
\dot a_1 &= - a_{1} + \frac{1}{0.246596963941606 e^{4.89 a_{2}} + 1} \\
\dot a_2 &= - a_{2} + \frac{1}{0.246596963941606 e^{4.89 a_{1}} + 1}
\end{aligned}$ \\[3pt]
021 & NP & $\begin{aligned}[t]
\dot a_1 &= a_{2} \\
\dot a_2 &= - 0.64 a_{2} - \sin{\left(a_{1} \right)} + 1.67
\end{aligned}$ \\[3pt]
022 & P & $\begin{aligned}[t]
\dot a_1 &= - 5 a_{2} - 5 a_{3} \\
\dot a_2 &= 5 a_{1} + 0.5 a_{2} \\
\dot a_3 &= 5 a_{3} \left(a_{1} - 5.7\right) + 1
\end{aligned}$ \\[3pt]
023 & P & $\begin{aligned}[t]
\dot a_1 &= 3.1 a_{1}^{2} a_{2} - 4.03 a_{1} + 1 \\
\dot a_2 &= - 3.1 a_{1}^{2} a_{2} + 3.03 a_{1}
\end{aligned}$ \\[3pt]
024 & P & $\begin{aligned}[t]
\dot a_1 &= 9.81 - 0.0021175 a_{1}^{2}
\end{aligned}$ \\[3pt]
025 & P & $\begin{aligned}[t]
\dot a_1 &= a_{1} \left(1.84 - 1.45 a_{2}\right) \\
\dot a_2 &= - a_{2} \left(3 - 1.62 a_{1}\right)
\end{aligned}$ \\[3pt]
026 & P & $\begin{aligned}[t]
\dot a_1 &= - 0.001 a_{1}^{5} + 0.04 a_{1}^{3} + 0.1 a_{1}
\end{aligned}$ \\[3pt]
027 & P & $\begin{aligned}[t]
\dot a_1 &= a_{1} \left(a_{3} - 0.7\right) - 3.5 a_{2} \\
\dot a_2 &= 3.5 a_{1} + a_{2} \left(a_{3} - 0.7\right) \\
\dot a_3 &= 0.1 a_{1}^{3} a_{3} - 0.333333333333333 a_{3}^{3} + 0.95 a_{3} \\
 &\quad - \left(a_{1}^{2} + a_{2}^{2}\right) \left(0.25 a_{3} + 1\right) + 0.65
\end{aligned}$ \\[3pt]
028 & P & $\begin{aligned}[t]
\dot a_1 &= a_{2} \\
\dot a_2 &= - 2.1 a_{1}
\end{aligned}$ \\[3pt]
029 & P & $\begin{aligned}[t]
\dot a_1 &= a_{2} \\
\dot a_2 &= - a_{1} + 0.886 a_{2} \left(1 - a_{1}^{2}\right)
\end{aligned}$ \\[3pt]
030 & NP & $\begin{aligned}[t]
\dot a_1 &= - 0.8 a_{1} \left(1 - a_{1}\right)^{1.2} + 0.2 a_{1}^{1.2} \left(1 - a_{1}\right)
\end{aligned}$ \\[3pt]
031 & P & $\begin{aligned}[t]
\dot a_1 &= - 5 a_{2} - 5 a_{3} \\
\dot a_2 &= 5 a_{1} + 1 a_{2} \\
\dot a_3 &= 5 a_{3} \left(a_{1} - 5.7\right) + 1
\end{aligned}$ \\[3pt]
032 & P & $\begin{aligned}[t]
\dot a_1 &= a_{2} \\
\dot a_2 &= - a_{1}^{3} + a_{1} - 0.18 a_{2}
\end{aligned}$ \\[3pt]
033 & P & $\begin{aligned}[t]
\dot a_1 &= - 10 a_{1} + 10 a_{2} \\
\dot a_2 &= - a_{1} a_{3} + 99.96 a_{1} - a_{2} \\
\dot a_3 &= a_{1} a_{2} - 2.66666666666667 a_{3}
\end{aligned}$ \\[3pt]
034 & P & $\begin{aligned}[t]
\dot a_1 &= 0.4 a_{1} \left(1 - 0.01 a_{1}\right) - 0.3
\end{aligned}$ \\[3pt]
035 & NP & $\begin{aligned}[t]
\dot a_1 &= -0.5 + \frac{1}{1 + 1.64872127070013 e^{- 1.04166666666667 a_{1}}}
\end{aligned}$ \\[3pt]
036 & NP & $\begin{aligned}[t]
\dot a_1 &= \cos{\left(a_{1} \right)} \cot{\left(a_{2} \right)} \\
\dot a_2 &= \left(4.2 \sin^{2}{\left(a_{2} \right)} + \cos^{2}{\left(a_{2} \right)}\right) \sin{\left(a_{1} \right)}
\end{aligned}$ \\[3pt]
037 & P & $\begin{aligned}[t]
\dot a_1 &= - 0.4 a_{1} a_{2} \\
\dot a_2 &= 0.4 a_{1} a_{2} - 0.314 a_{2}
\end{aligned}$ \\[3pt]
038 & P & $\begin{aligned}[t]
\dot a_1 &= - a_{1}^{3}
\end{aligned}$ \\[3pt]
039 & NP & $\begin{aligned}[t]
\dot a_1 &= \sin{\left(a_{2} \right)} \cos{\left(a_{1} \right)} + 1.432 \\
\dot a_2 &= \sin{\left(a_{2} \right)} \cos{\left(a_{1} \right)} + 0.972
\end{aligned}$ \\[3pt]
040 & P & $\begin{aligned}[t]
\dot a_1 &= - 5 a_{2} - 5 a_{3} \\
\dot a_2 &= 5 a_{1} - 1 a_{2} \\
\dot a_3 &= 5 a_{3} \left(a_{1} - 5.7\right) + 1
\end{aligned}$ \\[3pt]
041 & NP & $\begin{aligned}[t]
\dot a_1 &= 0.032 a_{1} \log{\left(2.29 a_{1} \right)}
\end{aligned}$ \\[3pt]
042 & P & $\begin{aligned}[t]
\dot a_1 &= a_{1}^{2} a_{2} - a_{1} + 2.4 a_{2} \\
\dot a_2 &= - a_{1}^{2} a_{2} - 2.4 a_{1} + 0.07
\end{aligned}$ \\[3pt]
043 & P & $\begin{aligned}[t]
\dot a_1 &= - 0.1107 a_{1}^{2} + 1.8 a_{1}
\end{aligned}$ \\[3pt]
044 & P & $\begin{aligned}[t]
\dot a_1 &= - a_{1} a_{2}^{2} - 0.5 a_{1} + 0.5 \\
\dot a_2 &= a_{1} a_{2}^{2} - 0.02 a_{2}
\end{aligned}$ \\[3pt]
045 & NP & $\begin{aligned}[t]
\dot a_1 &= - \frac{4 a_{1} a_{2}}{a_{1}^{2} + 1} - a_{1} + 8.9 \\
\dot a_2 &= 1.4 a_{1} \left(- \frac{a_{2}}{a_{1}^{2} + 1} + 1\right)
\end{aligned}$ \\[3pt]
046 & NP & $\begin{aligned}[t]
\dot a_1 &= 0.21 - \sin{\left(a_{1} \right)}
\end{aligned}$ \\[3pt]
047 & NP & $\begin{aligned}[t]
\dot a_1 &= \frac{a_{1}^{2}}{a_{1}^{2} + 1} - 0.55 a_{1} + 0.1
\end{aligned}$ \\[3pt]
048 & NP & $\begin{aligned}[t]
\dot a_1 &= a_{2} \\
\dot a_2 &= - 0.07 a_{2} \cos{\left(a_{1} \right)} - a_{2} - \sin{\left(a_{1} \right)}
\end{aligned}$ \\[3pt]
049 & P & $\begin{aligned}[t]
\dot a_1 &= 0.303030303030303 - 0.360750360750361 a_{1}
\end{aligned}$ \\[3pt]
050 & NP & $\begin{aligned}[t]
\dot a_1 &= - \frac{a_{1} a_{2}}{0.48 a_{1}^{2} + 1} - a_{1} + 18.3 \\
\dot a_2 &= - \frac{a_{1} a_{2}}{0.48 a_{1}^{2} + 1} + 11.23
\end{aligned}$ \\[3pt]
051 & P & $\begin{aligned}[t]
\dot a_1 &= a_{1}^{2} a_{2} - a_{1} + 0.24 \\
\dot a_2 &= - a_{1}^{2} a_{2} + 1.43
\end{aligned}$ \\[3pt]
052 & NP & $\begin{aligned}[t]
\dot a_1 &= - \sin{\left(a_{1} \right)} + 0.33 \sin{\left(a_{1} - a_{2} \right)} \\
\dot a_2 &= - \sin{\left(a_{2} \right)} - 0.33 \sin{\left(a_{1} - a_{2} \right)}
\end{aligned}$ \\[3pt]
053 & NP & $\begin{aligned}[t]
\dot a_1 &= \left(0.95157 \cos{\left(a_{1} \right)} - 0.0981\right) \sin{\left(a_{1} \right)}
\end{aligned}$ \\[3pt]
054 & P & $\begin{aligned}[t]
\dot a_1 &= - 5.1 a_{1} + 5.1 a_{2} \\
\dot a_2 &= - a_{1} a_{3} + 12 a_{1} - a_{2} \\
\dot a_3 &= a_{1} a_{2} - 1.67 a_{3}
\end{aligned}$ \\[3pt]
055 & NP & $\begin{aligned}[t]
\dot a_1 &= a_{2} \\
\dot a_2 &= - 0.64 a_{2} \left|{a_{2}}\right| - \sin{\left(a_{1} \right)} + 1.67
\end{aligned}$ \\[3pt]
056 & NP & $\begin{aligned}[t]
\dot a_1 &= - \frac{a_{1}^{2}}{a_{1}^{2} + 1} + 0.4 a_{1} \left(1 - 0.0105263157894737 a_{1}\right)
\end{aligned}$ \\[3pt]
057 & NP & $\begin{aligned}[t]
\dot a_1 &= - a_{1} + \frac{1}{0.246596963941606 e^{0.4 a_{2} + 0.89 a_{3}} + 1} \\
\dot a_2 &= 1 a_{1} - 1 a_{2} \\
\dot a_3 &= - a_{3} + \frac{1}{0.246596963941606 e^{0.89 a_{1} + 0.4 a_{4}} + 1} \\
\dot a_4 &= 1 a_{3} - 1 a_{4}
\end{aligned}$ \\[3pt]
058 & P & $\begin{aligned}[t]
\dot a_1 &= 0.79 a_{1} \left(1 - 0.0134589502018843 a_{1}\right)
\end{aligned}$ \\[3pt]
059 & P & $\begin{aligned}[t]
\dot a_1 &= a_{2} \\
\dot a_2 &= - a_{1} - 0.43 a_{2} \left(a_{1}^{2} - 1\right)
\end{aligned}$ \\[3pt]
060 & NP & $\begin{aligned}[t]
\dot a_1 &= a_{2} \\
\dot a_2 &= \left(\cos{\left(a_{1} \right)} - 0.93\right) \sin{\left(a_{1} \right)}
\end{aligned}$ \\[3pt]
061 & P & $\begin{aligned}[t]
\dot a_1 &= 0.23 a_{1}
\end{aligned}$ \\[3pt]
062 & NP & $\begin{aligned}[t]
\dot a_1 &= - \frac{0.9 a_{1}^{2}}{a_{1}^{2} + 449.44} + 0.78 a_{1} \left(1 - 0.0123456790123457 a_{1}\right)
\end{aligned}$ \\[3pt]
063 & P & $\begin{aligned}[t]
\dot a_1 &= 0.32 - 0.6 a_{1}
\end{aligned}$ \\[3pt]
\end{longtable}
\endgroup

\end{document}